\documentclass[11pt,a4paper]{article}
\usepackage[top=2.5cm,bottom=2.5cm,left=2.2cm,right=2.2cm]{geometry}
\usepackage[T1]{fontenc}
\usepackage[utf8]{inputenc}
\usepackage{color}
\usepackage{graphicx}
\usepackage{amsfonts}
\usepackage{extarrows}
\usepackage{amsmath,amsthm,amssymb,color}
\usepackage{subcaption}
\usepackage{xcolor}
\usepackage{eepic}
\usepackage{lineno}
\usepackage{enumerate}	

\usepackage{paralist}
\usepackage{cite}
\usepackage{algorithm}
\usepackage{algorithmicx}
\usepackage{algpseudocode}

\usepackage{longtable}
\usepackage{booktabs}

\usepackage{orcidlink} 

\usepackage{authblk}
\usepackage{mathtools}
\usepackage{pifont}
\usepackage[numbers,sort&compress]{natbib}

\usepackage{tikz}

\usepackage{hyperref} 
\usepackage[nameinlink]{cleveref} 
\hypersetup
{
	colorlinks=true,
	linkcolor=blue,
	filecolor=blue,
	urlcolor=blue,
	citecolor=cyan,
}

\usepackage{url}
\usepackage{mathtools}
\newtheorem{lemma}{Lemma}[section]
\crefname{lemma}{Lemma}{Lemmas} 
\newtheorem{theorem}[lemma]{Theorem}
\crefname{theorem}{Theorem}{Theorems}

\crefname{corollary}{Corollary}{Corollaries}
\crefname{problem}{Problem}{Problems}

\crefname{proposition}{Proposition}{Propositions}

\newtheorem{claim}[]{Claim}
\crefname{claim}{Claim}{Claims}

\crefname{conjecture}{Conjecture}{Conjectures}
\newtheorem{observation}[lemma]{Observation}
\crefname{observation}{Observation}{Observations}

\crefname{section}{Section}{Sections}
\newcommand{\gD}{\mathbf{D}}

\usepackage{xcolor}

\begin{document}
\title{\bf Perfect divisibility of some $P_5$-free graphs}

\author{Wenlong Zhong\footnote{Email: 2364810512@qq.com.}}

	\author{Kaiyang Lan\orcidlink{0000-0002-2739-9053}
		\footnote{Email: kylan95@126.com (corresponding author).}}

\affil{\footnotesize School of Mathematics and Statistics\\
	Minnan Normal University, Zhangzhou, 363000, Fujian, China}

		\date{}
	\maketitle

\begin{abstract}
	A graph \(G\) is \textit{perfectly divisible} if every nonempty induced subgraph $H$ of \(G\)
	has a vertex partition $(P,Q)$ with $H[P]$ perfect and $\omega(H[Q])<\omega(H)$.
	Ho\`ang (2026) conjectured that \(P_5\)-free graphs are perfectly divisible.
	We prove this conjecture for both \(J\)-free and \(\overline{J}\)-free graphs.
	Here, \(J\) is the graph obtained from a diamond (i.e., $K_4$ minus one edge) by attaching a pendant vertex adjacent to a vertex of degree three in the diamond, and \(\overline{J}\) is the complement of \(J\).


\end{abstract}


	\section{Introduction}\label{sec:intro}

Throughout this paper, all graphs are finite, simple, and undirected.
Let $G$ be a graph.
For a positive integer $k$, we use $P_k$ and $C_k$ to denote a path and a cycle on $k$ vertices, respectively.
For $X\subseteq V(G)$, let $G[X]$ denote the subgraph induced by $X$.
A set of pairwise adjacent vertices is called a \textit{clique}, whereas a set of pairwise nonadjacent vertices is called a \textit{stable set}.
We use $\omega(G)$, $\chi(G)$, and $\alpha(G)$ to denote the clique number, chromatic number, and independence number of $G$, respectively.
For $x\in V(G)$, let $N(x)$ be the set of neighbors of $x$, and let $N[x]=N(x)\cup\{x\}$.
For $X\subseteq V(G)$, put $N(X)=\left(\bigcup_{x\in X}N(x)\right)\setminus X$ and $M(X)=V(G)\setminus\bigl(X\cup N(X)\bigr)$.
For disjoint subsets $X,Y\subseteq V(G)$, we say that $X$ is \textit{complete} (resp. \textit{anticomplete}) to $Y$ if every vertex of $X$ is adjacent (resp. nonadjacent) to every vertex of $Y$.
We say that $X$ is \textit{mixed} to $Y$ if it is neither complete nor anticomplete to $Y$.
For two sets $X$ and $Y$, we write $X\cup Y$ for their disjoint union.
For two vertex disjoint graphs $G_1$ and $G_2$, their disjoint union is denoted by $G_1\cup G_2$ and is the graph with vertex set $V(G_1)\cup V(G_2)$ and edge set $E(G_1)\cup E(G_2)$.

For a graph \(F\), a graph $G$ is called \textit{$F$-free} if it has no induced subgraph isomorphic to $F$; for graphs \(F_1,F_2\), $G$ is \textit{$(F_1,F_2)$-free} if it is both $F_1$-free and $F_2$-free.
The \textit{complement} of $G$, denoted by $\overline G$, is the graph on $V(G)$ in which two distinct vertices are adjacent precisely when they are nonadjacent in $G$.
An induced cycle of length at least four in a graph is called a \textit{hole}, and the complement of a hole is called an \textit{antihole}.
A hole with an odd number of vertices is an \textit{odd hole}; an antihole with an odd number of vertices is an \textit{odd antihole}.
A graph is \textit{perfect} if $\chi(H)=\omega(H)$ for every induced subgraph $H$ of $G$.
A \textit{perfect division} of a nonempty graph $H$ is a partition $V(H)=A\cup B$ such that $H[A]$ is perfect and $\omega(H[B])<\omega(H)$.
A graph is \textit{perfectly divisible} if every nonempty induced subgraph admits a perfect division.
We adopt the convention that $\omega(\emptyset)=0$.
A graph is \textit{minimally non-perfectly divisible} (or \textit{MNPD} for short) if it is not perfectly divisible, but each of its proper induced subgraphs is perfectly divisible.

A \textit{chord} of a cycle is an edge joining two nonconsecutive vertices of the cycle.
Let $H$ be a graph with an ordering $v_1,v_2,\ldots,v_n$ of its vertices.
For each $i\in\{1,2,\ldots,n\}$, define $N_H^+(v_i)=\{v_j:j>i,\ v_iv_j\in E(H)\}$ and $N_H^-(v_i)=\{v_j:j<i,\ v_iv_j\in E(H)\}$.
We call these sets the \textit{later neighborhood} and the \textit{earlier neighborhood} of $v_i$, respectively. An ordering $v_1,v_2,\ldots,v_n$ of $V(H)$ is a \textit{perfect elimination ordering} if $N_H^+(v_i)$ is a clique for every $i\in\{1,2,\ldots,n\}$.
A graph is \textit{chordal} if every cycle of length at least four has a chord.


For a graph \(G\), a vertex subset \(X\) with \(2 \le |X| \le |V(G)|-1\) is called a \textit{homogeneous set} if every vertex outside \(X\) is either complete or anticomplete to \(X\).
A homogeneous set that induces a clique is called a \textit{clique homogeneous set}.
A \textit{clique cutset} is a clique whose deletion disconnects the graph.
A clique of cardinality $\omega(G)$ is called a \textit{maximum clique}, while an inclusion-wise maximal clique need not be maximum.
A set $S\subseteq V(G)$ is a \textit{perfect transversal} if $G[S]$ is perfect and $S$ intersects every maximum clique of $G$.
Equivalently, $S$ is a perfect transversal if and only if $(S,V(G)\setminus S)$ is a perfect division.
We shall also use \textit{substitution}, defined as replacing a vertex \(u\) by a graph \(F\) such that every vertex of \(F\) is adjacent to exactly the former neighbors of \(u\) outside \(F\).

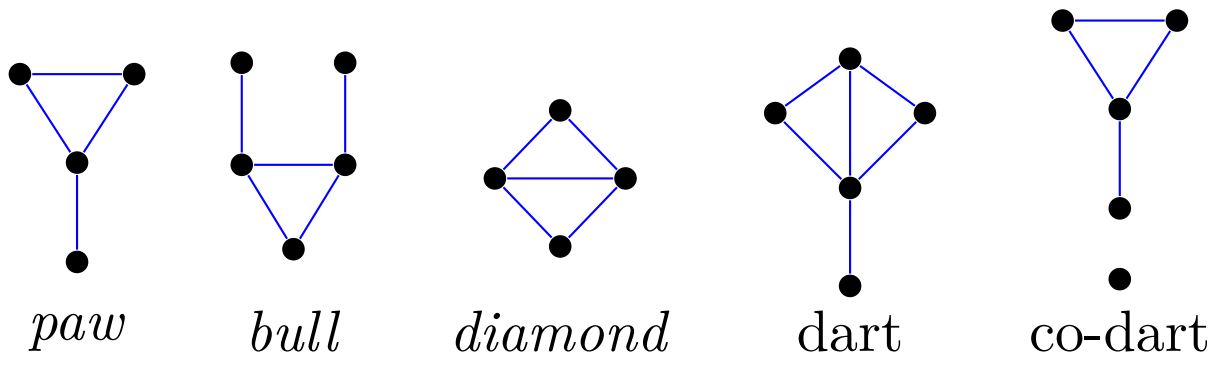
\begin{figure}[htbp]
	\centering
	\setlength{\tabcolsep}{8pt}
	\renewcommand{\arraystretch}{1.2}
	
	\begin{tabular}{@{}ccccc@{}}
		\begin{tikzpicture}[scale=0.9, every node/.style={circle,fill=black,inner sep=1.5pt}]
			\node (a) at (-0.42,0.9) {};
			\node (b) at (0.42,0.9) {};
			\node (c) at (0,0.25) {};
			\node (d) at (0,-0.48) {};
			\draw[blue] (a)--(b)--(c)--(a);
			\draw[blue] (c)--(d);
			\node[draw=none,fill=none,rectangle] at (0,-1.0) {\textit{paw}};
		\end{tikzpicture}
		&
		\begin{tikzpicture}[scale=0.9, every node/.style={circle,fill=black,inner sep=1.5pt}]
			\node (a) at (-0.38,0.95) {};
			\node (b) at (0.38,0.95) {};
			\node (c) at (-0.38,0.2) {};
			\node (d) at (0.38,0.2) {};
			\node (e) at (0,-0.42) {};
			\draw[blue] (a)--(c);
			\draw[blue] (b)--(d);
			\draw[blue] (c)--(d)--(e)--(c);
			\node[draw=none,fill=none,rectangle] at (0,-1.02) {\textit{bull}};
		\end{tikzpicture}
		&
		\begin{tikzpicture}[scale=0.9, every node/.style={circle,fill=black,inner sep=1.5pt}]
			\node (a) at (0,1.0) {};
			\node (b) at (-0.48,0.5) {};
			\node (c) at (0.48,0.5) {};
			\node (d) at (0,0) {};
			\draw[blue] (a)--(b)--(d)--(c)--(a);
			\draw[blue] (b)--(c);
			\node[draw=none,fill=none,rectangle] at (0,-0.62) {\textit{diamond}};
		\end{tikzpicture}
		
		&
		\begin{tikzpicture}[scale=0.9, every node/.style={circle,fill=black,inner sep=1.5pt}]
			\node (h) at (0,0) {};
			\node (p) at (-0.55,0.55) {};
			\node (q) at (0,0.95) {};
			\node (r) at (0.55,0.55) {};
			\node (s) at (0,-0.72) {};
			\draw[blue] (h)--(p) (h)--(q) (h)--(r) (p)--(q) (q)--(r) (h)--(s);
			\node[draw=none,fill=none,rectangle] at (0,-1.05) {dart};
		\end{tikzpicture}
		&
		\begin{tikzpicture}[scale=0.9, every node/.style={circle,fill=black,inner sep=1.5pt}]
			\node (a) at (-0.42,0.9) {};
			\node (b) at (0.42,0.9) {};
			\node (c) at (0,0.25) {};
			\node (d) at (0,-0.48) {};
			\node (e) at (0,-1.0) {};
			\draw[blue] (a)--(b)--(c)--(a);
			\draw[blue] (c)--(d);
			\node[draw=none,fill=none,rectangle] at (0,-1.38) {co-dart};
		\end{tikzpicture}
	\end{tabular}
	
	\caption{Illustration of some forbidden graphs.}
	\label{fig:forbidden}
\end{figure}

In the sequel, we use several small graphs. 
A \textit{paw} consists of a triangle and a pendant vertex adjacent to exactly one vertex of the triangle. 
A \textit{bull} consists of a triangle together with two pendant vertices attached to two distinct vertices of the triangle. 
A \textit{diamond} is obtained from \(K_4\) by deleting one edge. 
A \textit{dart} is obtained from a diamond by adding a pendant vertex adjacent to a vertex of degree three in the diamond. 
A \textit{co-dart} is the complement of a dart; equivalently, it is the disjoint union of a paw and an isolated vertex. 
See \autoref{fig:forbidden} for a depiction.

Perfect divisibility extends some of the structural features of perfect graphs to graphs that need not themselves be perfect. For example, $C_5$ is imperfect but perfectly divisible.
Moreover, repeated application of perfect divisions gives $
\chi(G)\leq \binom{\omega(G)+1}{2}$
for every perfectly divisible graph $G$~(see \cite{chudnovsky2019}).
Thus, perfect divisibility provides a structural method for obtaining chromatic bounds.
A graph class $\mathcal{G}$ is called \textit{$\chi$-bounded} if there is a function $f$ such that $\chi(H)\leq f(\omega(H))$ for every $H\in\mathcal{G}$; such a function is called a \textit{$\chi$-binding function}.

The chromatic number of $P_5$-free graphs has received considerable attention. For the general class of $P_5$-free graphs, Scott, Seymour, and Spirkl~\cite{scott2023} proved that every such graph $G$ with $\omega(G)\geq 3$ satisfies
$
\chi(G)\leq \omega(G)^{\log_2\omega(G)}.
$
This gives a near-polynomial $\chi$-binding function for the class of $P_5$-free graphs.
A recent result of Nguyen \cite{Nguyen2025} gives a polynomial bound, improving the near-polynomial bound of Scott, Seymour, and Spirkl~\cite{scott2023}.
Stronger bounds are known for several subclasses.
In particular, Schiermeyer~\cite{schiermeyer2017} proved that every connected $(P_5,J)$-free graph $G$ satisfies $\chi(G)\leq\omega^2(G)$.
Brause and  Gei{\ss}er~\cite{brause2021} subsequently determined the asymptotic order of the optimal $\chi$-binding function for the class of $(P_5,J)$-free graphs.
Their result identifies the optimal $\chi$-binding function for $(P_5,\textup{dart})$-free graphs with that for $3K_1$-free graphs; the asymptotic estimate follows from the Ramsey-number bound of Kim~\cite{kim1995}.
Xu and Zhang~\cite{xu2023} also obtained the explicit bound $\chi(G)\leq \frac{3}{4}\omega^2(G)$ for every $(P_5,\textup{dart})$-free graph $G$.
These coloring results describe the relation between the chromatic number and the clique number, while perfect divisibility gives additional information about the structure of the graph.

Several perfect divisibility results are also known for subclasses of $P_5$-free graphs. Chudnovsky and Sivaraman~\cite{chudnovsky2019} proved that every $(P_5,\mathrm{bull})$-free graph is perfectly divisible.
These results show that forbidding a further induced subgraph can lead to useful decomposition properties.
Motivated by this line of research, we study two further hereditary classes, namely the $(P_5,\textup{dart})$-free graphs and the $(P_5,\textup{co-dart})$-free graphs.

For convenience, in the rest of this paper, we use \(J\) to denote the dart graph and \(\overline{J}\) to denote the co-dart graph. 
Our main results are stated in the following theorems.

\begin{theorem}\label{thm:main}
	Every $(P_5,J)$-free graph is perfectly divisible.
\end{theorem}

\begin{theorem}\label{thm:codart}
	Every $(P_5,\overline{J})$-free graph is perfectly divisible.
\end{theorem}

We will present the preliminary lemmas in Section~\ref{sec:pre} and prove Theorems~\ref{thm:main}, and~\ref{thm:codart} in Section~\ref{sec3}.

	\section{Preliminaries}\label{sec:pre}
	
	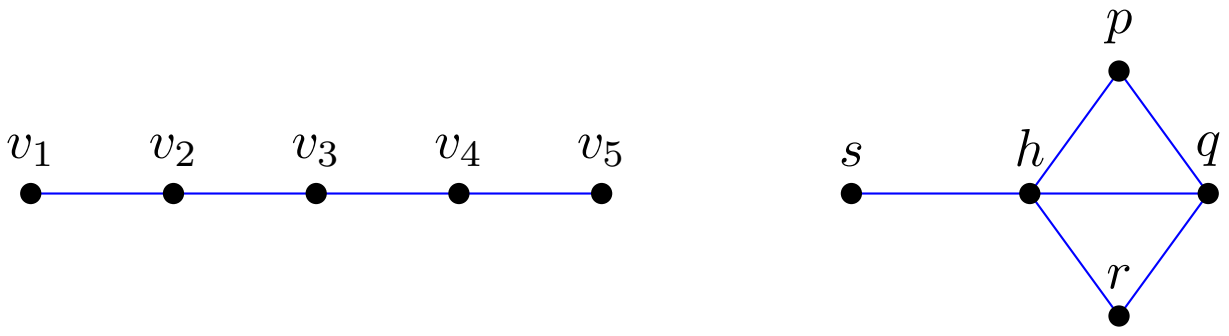
\begin{figure}[htbp]
		\centering
		\begin{tikzpicture}[x=1.18cm,y=0.81cm,
			longpath/.style={dash pattern=on 3pt off 2pt},
			every node/.style={font=\small,inner sep=2pt}]
			\coordinate (v1) at (-1.6,0);
			\coordinate (v2) at (-0.8,0);
			\coordinate (v3) at (0,0);
			\coordinate (v4) at (0.8,0);
			\coordinate (v5) at (1.6,0);
			
			\draw[blue] (v1)--(v2) (v2)--(v3) (v3)--(v4) (v4)--(v5);
			
			\fill (v1) circle (2pt) (v2) circle (2pt) (v3) circle (2pt) (v4) circle (2pt) (v5) circle (2pt);
			
			\node[above=3pt] at (v1) {$v_1$};
			\node[above=3pt] at (v2) {$v_2$};
			\node[above=3pt] at (v3) {$v_3$};
			\node[above=3pt] at (v4) {$v_4$};
			\node[above=3pt] at (v5) {$v_5$};
			
			\coordinate (u1) at (3,0);
			\coordinate (u2) at (4,0);
			\coordinate (u3) at (4.5,1);
			\coordinate (u4) at (5,0);
			\coordinate (u5) at (4.5,-1);
			
			\draw[blue] (u1)--(u2) (u2)--(u3) (u3)--(u4) (u4)--(u5) (u2)--(u4) (u2)--(u5);
			
			\fill (u1) circle (2pt) (u2) circle (2pt) (u3) circle (2pt) (u4) circle (2pt) (u5) circle (2pt);
			
			\node[above=3pt] at (u1) {$s$};
			\node[above=3pt] at (u2) {$h$};
			\node[above=3pt] at (u3) {$p$};
			\node[above=3pt] at (u4) {$q$};
			\node[above=3pt] at (u5) {$r$};
		\end{tikzpicture}
		\caption{A $\mathbf{P}(v_1,v_2,v_3,v_4,v_5)$ and a $\mathbf{D}(h;p-q-r;s)$.}
		\label{fig:p5}
	\end{figure}
	
We use $\mathbf{P}(v_1,v_2,v_3,v_4,v_5)$ to indicate that the vertices
$v_1,v_2,v_3,v_4,v_5$ induce a $P_5$ in the specified order.
Similarly, $\mathbf{D}(h;p-q-r;s)$ indicates that these vertices
induce a graph \(J\) whose edge set is $\{hp,hq,hr,hs,pq,qr\}$.
See \autoref{fig:p5} for a depiction.

We shall use several classical results in the proofs. We collect below some known results that will be
used throughout the proofs. These results provide
the structural and decomposition tools needed for
our subsequent arguments. We begin with the
following lemma due to Brandst\"adt and Mosca~\cite[Lemma 1(ii)]{brandstadt2015}.
\begin{lemma}[\cite{brandstadt2015}]\label{lem:BM}
	Let $G$ be a \(J\)-free graph containing an antihole $H\cong\overline{C_k}$, where $k\geq 7$.
	Label the vertices of $H$ as $v_1,\ldots,v_k$ so that
	\[
	v_iv_{i+1}\notin E(G),\quad i=1,\ldots,k,
	\]
	where the indices are taken modulo $k$, and put \(H^+:=N(H)\cap N(M(H))\).
	If $H^+\neq\emptyset$, then, for every $x\in H^+$, the integer
	$k$ is even and \(N_H(x)=\{v_1,v_3,\ldots,v_{k-1}\}\) or \(N_H(x)=\{v_2,v_4,\ldots,v_k\}\), where $N_H(x):=N(x)\cap V(H)$.
\end{lemma}

\begin{lemma}\label{lem:antihole}
	Let $G$ be a connected \(J\)-free graph.
	Then, for every $v\in V(G)$, the induced subgraph $G[M(v)]$ contains no odd antihole of length at least seven.
\end{lemma}
\begin{proof}
	Suppose, for a contradiction, that $G[M(v)]$ contains an  odd antihole $H\cong\overline{C_{2k+1}}$, where $k\geq 3$.
	Since $H\subseteq M(v)$, the vertex $v$ is anticomplete to $H$, and hence $v\in M(H)$.
As $G$ is connected, there exists a path from $v$ to $H$.
Choose a shortest such path, say \(P=v=p_0,p_1,\ldots,p_{\ell}=h\), \(h\in V(H)\).
Since $v\in M(H)$, we have $\ell\geq 2$.
Let $y=p_{\ell-2}$ and $x=p_{\ell-1}$.
	By the minimality of $P$, the vertex $y$ has no neighbor in $H$. Thus $y\in M(H)$.
	On the other hand, $x$ is adjacent to $h\in V(H)$, and hence $x\in N(H)$. Moreover, $xy\in E(G)$, so $x\in N(M(H))$.
	Consequently, $H^+:=N(H)\cap N(M(H))\neq\emptyset$.
	By Lemma~\ref{lem:BM}, the existence of a vertex in $H^+$ implies that $|V(H)|$ is even.
	This contradicts the fact that $H$ is an odd antihole.
	Therefore, $G[M(v)]$ contains no odd antihole of length at least seven.
	This proves Lemma~\ref{lem:antihole}.\nobreak
\end{proof}


The next result is due to Ho\`ang~\cite[Theorem 1.4]{hoang2026}.
\begin{lemma}[\cite{hoang2026}]\label{lem:cutset}
	Every $P_5$-free MNPD graph has no clique cutset.
\end{lemma}

The following result is known as the Replication Lemma of Lov\'asz~\cite[Theorem~1]{lovasz1972}.
\begin{lemma}[\cite{lovasz1972}]\label{lovasz}
	Let $G$ be a perfect graph and $v\in V(G)$. Let $G'$ be obtained from $G$ by adding a vertex $v'$ such that $N_{G'}(v')=N_G(v)\cup\{v\}$. Then $G'$ is perfect.
\end{lemma}

The following theorem is the Strong Perfect Graph
Theorem due to Chudnovsky, Robertson, Seymour, and Thomas~\cite[Theorem 1.2]{spgt2006}.
\begin{lemma}[\cite{spgt2006}]
	\label{lem:spgt}
	A graph $G$ is perfect if and only if it contains neither an odd hole nor an odd antihole as an induced subgraph.
\end{lemma}

\begin{observation}\label{obs:connected}
	Every MNPD graph is connected.
\end{observation}

\begin{proof}
	Suppose, for contradiction, that $G$ is disconnected, with connected
	components $C_1,\dots,C_k$, $k\ge 2$. Each $C_i$ is a proper induced
	subgraph of $G$, so by the minimality of \(G\), $C_i$ admits
	a perfect division $(P_i,R_i)$: $P_i$ is perfect and
	$\omega(R_i)<\omega(C_i)$.
	Set $P=\bigcup_{i=1}^{k}P_i$ and $R=\bigcup_{i=1}^{k}R_i$. Since the
	components are pairwise non-adjacent, $P$ is a disjoint union of perfect
	graphs, hence perfect.
	Moreover, \(\omega(R)=\max_{i}\omega(R_i)<\max_{i}\omega(C_i)=\omega(G)\).
	Thus $(P,R)$ is a perfect division of $G$, a
	contradiction. Hence $G$ is connected.
	This proves Observation~\ref{obs:connected}.
\end{proof}

\begin{lemma}\label{lem:holeexists}
	Let $G$ be a $(P_5,J)$-free MNPD graph.
	Then $G$ contains a hole $A$ of length~five with $M(A)\neq\emptyset$.
\end{lemma}

\begin{proof}
	Let $G$ be as in the statement, and fix $v\in V(G)$.
	Then \(G\) is connected by Observation~\ref{obs:connected}.
	Suppose first that $G[M(v)]$ is perfect. Since $v$
	is isolated in $G[M(v)\cup\{v\}]$, the graph $G[M(v)\cup\{v\}]$ is then perfect as well. Moreover, every clique in $N(v)$ extends by $v$ to a
	clique of $G$, so $\omega(G[N(v)])<\omega(G)$.
	Hence $M(v)\cup\{v\}$ and $N(v)$ form a perfect division of $G$, a
	contradiction.
	Therefore $G[M(v)]$ is imperfect.
	By Lemma~\ref{lem:spgt} together with
	Lemma~\ref{lem:antihole}, the graph $G[M(v)]$ contains an odd hole.
	Since every odd hole of length at least seven contains an induced
	$P_5$, and $G[M(v)]$ is $P_5$-free as an induced subgraph of $G$,
	this hole has length five.
	Denote this hole by $A$. Since $A\subseteq M(v)$, the vertex $v$ belongs to $M(A)$.
	This proves Lemma~\ref{lem:holeexists}.
\end{proof}
\label{def:complete-multipartite}

A graph is \textit{complete multipartite} if its vertex set can be partitioned into stable sets such that two distinct vertices are adjacent exactly when they belong to different parts.
The following characterization is due to Olariu~\cite[Theorem 1]{Olariu1988}.

\begin{lemma}[\cite{Olariu1988}]\label{lem:olariu}
	Let $H$ be a connected paw-free graph.
	Then $H$ is either triangle-free or complete multipartite.
\end{lemma}

We now establish a general structural property of MNPD graphs, namely, that every homogeneous set must be a clique.
This property will be used throughout the subsequent arguments.

\begin{lemma}\label{thm:homogeneous}
	Every homogeneous set in an MNPD graph is a clique.
\end{lemma}
\begin{proof}
	Suppose, to the contrary, that \(G\) is an MNPD graph containing a homogeneous set \(M\) that is not a clique.
	Then \(G\) is connected by Observation~\ref{obs:connected}.
	Choose a maximum clique $K$ of $G[M]$ and put
	\[
	G'=G[(V(G)\setminus M)\cup K].
	\]
	Since $M$ is not a clique, $M\setminus K\ne\emptyset$; 
	thus $G'$ is a proper induced subgraph of $G$, and hence is
	perfectly divisible.
	
	\begin{claim}\label{claim:homogeneous1}
		$\omega(G')=\omega(G)$.
		
	\end{claim}
	
	\begin{proof}
		Let $Q$ be a maximum clique of $G$. If $Q\cap M=\emptyset$, then $Q$ remains a
		clique of $G'$. Otherwise, every vertex of $Q\setminus M$ is
		complete to $M$, because $M$ is homogeneous. Moreover,
		$Q\cap M$ must be a maximum clique of $G[M]$; replacing it
		by a larger clique would contradict the maximal size of $Q$.
		Consequently, $(Q\setminus M)\cup K$ is a clique of $G'$ of size $|Q|$.
		We have proved $\omega(G')\ge\omega(G)$, and the reverse inequality follows from $G'$ as an induced subgraph of \(G\).
		This proves Claim~\ref{claim:homogeneous1}.
	\end{proof}
	
	As $G'$ is perfectly divisible, it has a perfect division $V(G')=A'\cup B'$ such that $G'[A']$ is perfect and $\omega(G'[B'])<\omega(G')$.
	Suppose first that $A'\cap K=\emptyset$.
	We show that $A'$ is also a perfect transversal of $G$.
	If $Q$ is a maximum clique of $G$ with $Q\cap M=\emptyset$, then by Claim~\ref{claim:homogeneous1}, $Q$ is a maximum clique of $G'$ and intersects $A'$.
	If $Q\cap M\ne\emptyset$, the
	replacement clique $(Q\setminus M)\cup K$ has size $\omega(G)=\omega(G')$ (by Claim~\ref{claim:homogeneous1}), and thus is maximum in
	$G'$, so it intersects $A'$ outside $K$, and hence in $Q\setminus M$.
	Thus $A'$ intersects every maximum clique of $G$, a contradiction to the choice of $G$.
	
	Suppose now that $A'\cap K\neq\emptyset$.
	We may therefore take $k\in A'\cap K$. Because $M$ is a
	proper vertex set, $G[M]$ is also a proper induced subgraph
	of $G$ and so has a perfect transversal $A_M$. Set \(A=(A'\setminus K)\cup A_M\).
	The graph $G'[(A'\setminus K)\cup\{k\}]$ is perfect, as it is an
	induced subgraph of $G'[A']$. Since every vertex outside $M$
	is either complete or anticomplete to $M$, the graph $G[A]$
	is obtained from $G'[(A'\setminus K)\cup\{k\}]$ by substituting the
	perfect graph $G[A_M]$ for $k$.
	Therefore, by the substitution property of perfect graphs(by Lemma~\ref{lovasz}) , $G[A]$ is perfect.
	It remains to check that $A$ intersects every maximum clique \(Q\) of \(G\).
	If $Q\cap M=\emptyset$, by Claim~\ref{claim:homogeneous1}, it is a maximum clique of
	$G'$, and any intersection with $A'$ lies outside $K$;
	thus $Q\cap A\ne\emptyset$. If $Q\cap M\ne\emptyset$,
	then, as shown above, $Q\cap M$ is a maximum clique of
	$G[M]$, and hence intersects $A_M\subseteq A$. In both cases
	$Q\cap A\ne\emptyset$.
	Thus $A$ is a perfect transversal of $G$, yielding a perfect
	division $(A, V(G)\setminus A)$, contrary to the assumption that $G$ is MNPD.
	This proves Lemma~\ref{thm:homogeneous}.
\end{proof}

\begin{lemma}\label{lem:codart-clique-homogeneous}
	Let \(G\) be a \(\overline{J}\)-free MNPD graph.
	If \(G\) contains a homogeneous set $X$, then \(X\) is not a clique.
\end{lemma}

\begin{proof}
	Suppose, for a contradiction, that $G$ is a \(\overline{J}\)-free MNPD
	graph containing a clique homogeneous set $X$.
	Then \(G\) is connected by Observation~\ref{obs:connected}.
	Let $N=N(X)$ and $M=V(G)\setminus(X\cup N)$.
	Since $X$ is homogeneous, $X$ is complete to $N$ and anticomplete to $M$.
	We consider two cases.
	
	\smallskip
	\noindent\textit{Case 1.} $M=\emptyset$.
	Since $X$ is a proper subset of $V(G)$, we have
	$N=V(G)\setminus X\neq\emptyset$. By the minimality
	of $G$, the proper subgraph $G[N]$ is perfectly divisible.
	Hence there exists a partition $N=A\cup B$ such that
	$G[A]$ is perfect and $\omega(G[B])<\omega(G[N])$.
	Since $X$ is complete to $N$, the graph $G[A\cup X]$
	is the complete join of the perfect graphs $G[A]$ and
	$G[X]$, and is therefore perfect. Moreover, since $G$
	is the complete join of $G[X]$ and $G[N]$, we have
	$\omega(G)=|X|+\omega(G[N])$. Consequently,
	$\omega(G[B])<\omega(G[N])<\omega(G)$. Thus
	$(A\cup X,B)$ is a perfect division of $G$,
	contrary to the assumption that $G$ is MNPD.
	Therefore, $M\neq\emptyset$.
	
	\smallskip
	\noindent\textit{Case 2.} $M\neq\emptyset$.
	We first show that $G[M]$ is paw-free. Indeed, if
	$G[M]$ contained a paw $P$, then any vertex $x\in X$
	would be anticomplete to $P$. Consequently, the subgraph
	on $V(P)\cup\{x\}$ would be a \(\overline{J}\), a contradiction.
	
	Next, we establish the following adjacency property.
	For any $y\in N$, let $S=N(y)\cap M$ and
	$T=M\setminus S$. We claim that if $S\neq\emptyset$
	and $T\neq\emptyset$, then $S$ is complete to $T$.
	To see this, choose distinct vertices $x_1,x_2\in X$.
	Since $y\in N$ and $X$ is homogeneous, $y$ is complete
	to $X$. Hence $G[\{x_1,x_2,y\}]$ is a triangle.
	For any $s\in S$, the vertex $s$ is adjacent to $y$
	and nonadjacent to $x_1,x_2$. Thus
	$G[\{x_1,x_2,y,s\}]$ is a paw. Now let $t\in T$.
	By definition, $t$ is nonadjacent to $y$, and since
	$X$ is anticomplete to $M$, $t$ is also nonadjacent
	to $x_1,x_2$. If $st\notin E(G)$, then $t$ is isolated
	from the paw on $G[\{x_1,x_2,y,s\}]$. This gives a \(\overline{J}\), a contradiction. Therefore, $st\in E(G)$.
	Since $s\in S$ and $t\in T$ are arbitrary, $S$ is
	complete to $T$.
	
	We now prove that $G[M]$ is perfect. Suppose, for a
	contradiction, that $G[M]$ is imperfect. By
	Lemma~\ref{lem:spgt}, $G[M]$ contains an odd hole
	or an odd antihole.
	A paw-free graph contains no odd antihole of length
	at least seven. Indeed, suppose that
	$v_1,v_2,\ldots,v_\ell$ form an odd antihole, where
	$\ell\geq 7$, with the vertices labelled in the cyclic
	order of the underlying cycle. Then
	$G[\{v_1,v_3,v_5\}]$ is a triangle, while $v_2$
	is adjacent to $v_5$ and nonadjacent to $v_1,v_3$.
	Hence $G[\{v_1,v_2,v_3,v_5\}]$ is a paw,
	a contradiction. Since an odd antihole of length
	five is isomorphic to $C_5$, it follows that
	$G[M]$ contains an odd hole $H$.
	Let $C$ be the connected component of $G[M]$
	containing $H$. By the preceding argument, $C$ is
	a connected paw-free graph. By Lemma~\ref{lem:olariu},
	$C$ is either triangle-free or complete multipartite.
	Since a complete multipartite graph contains no odd
	hole, and $C$ contains $H$, we conclude that $C$
	is triangle-free.
	
	We next show that $C$ is a homogeneous set of $G$.
	Let $y\in N$, and put $S=N(y)\cap M$ and
	$T=M\setminus S$. If $S=\emptyset$ or $T=\emptyset$,
	then $y$ is, respectively, anticomplete or complete
	to $C$. Suppose that both $S$ and $T$ are nonempty.
	By the adjacency property proved above, $S$ is
	complete to $T$.
	If $C$ meets both $S$ and $T$, then
	$C\cap S$ and $C\cap T$ must both be stable sets.
	Indeed, an edge in either set, together with any
	vertex of the other set, would form a triangle,
	because $S$ is complete to $T$. Thus $C$ would be
	bipartite, contradicting the fact that $C$ contains
	the odd hole $H$. Therefore, $C\subseteq S$ or
	$C\subseteq T$. It follows that $y$ is either complete
	or anticomplete to $C$.
	Furthermore, $X$ is anticomplete to $C$, and every
	vertex of $M\setminus C$ is anticomplete to $C$,
	because $C$ is a connected component of $G[M]$.
	Hence every vertex outside $C$ is either complete
	or anticomplete to $C$. Consequently, $C$ is a
	homogeneous set of $G$.
	Since $C$ contains an odd hole, $G[C]$ is not a
	clique. Moreover, $C$ is proper because $X$ is
	nonempty and disjoint from $C$. This contradicts
	the fact that every MNPD graph contains no non-clique
	homogeneous set, by Lemma~\ref{thm:homogeneous}.
	Therefore, $G[M]$ is perfect.
	
	Finally, put $A=X\cup M$ and $B=N$. Since $X$ is
	anticomplete to $M$, and both $G[X]$ and $G[M]$
	are perfect, $G[A]$ is perfect.
	If $N=\emptyset$, then $G$ is the disjoint union
	of the two perfect graphs $G[X]$ and $G[M]$.
	Thus $G$ itself is perfect, and hence perfectly
	divisible, contradicting the assumption that $G$
	is MNPD. Therefore, $N\neq\emptyset$.
	Let $Q$ be a maximum clique of $G[N]$. Since $X$
	is complete to $N$, the set $X\cup Q$ is a clique
	of $G$. Hence $\omega(G)\geq |X|+\omega(G[N])$.
	Since $|X|\geq 2$, we obtain
	$\omega(G[B])=\omega(G[N])<\omega(G)$.
	Thus $(A,B)$ is a perfect division of $G$,
	a  contradiction.
	Therefore, every \(\overline{J}\)-free MNPD graph contains no clique homogeneous set.
	This proves Lemma~\ref{lem:codart-clique-homogeneous}.
\end{proof}
The following characterization of chordal graphs is due to
Fulkerson and Gross~\cite[Section~7, pp.~851--852]{fulkerson1965}.

\begin{lemma}[\cite{fulkerson1965}]
	\label{lem:chordal-peo}
	A graph is chordal if and only if it has a perfect elimination ordering.
\end{lemma}

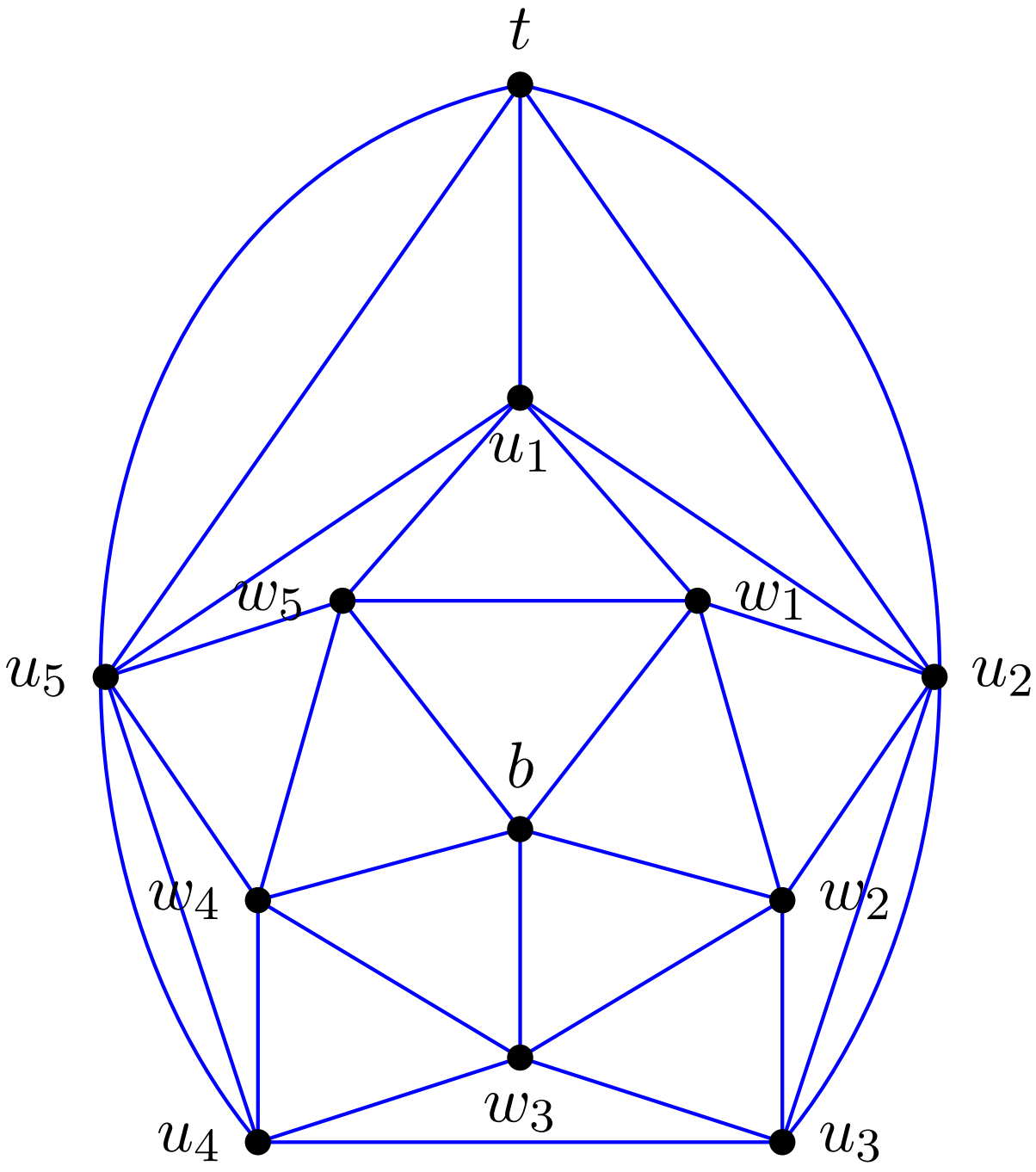
\begin{figure}[htbp]
	\centering
	\begin{tikzpicture}[
		scale=1.3,
		transform shape,
		line width=0.8pt,
		line cap=round,
		line join=round
		]
		
		\coordinate (t)  at (0,4.4);
		\coordinate (u1) at (0,2.55);
		\coordinate (u2) at (2.45,0.9);
		\coordinate (u3) at (1.55,-1.85);
		\coordinate (u4) at (-1.55,-1.85);
		\coordinate (u5) at (-2.45,0.9);
		
		\coordinate (w1) at (1.05,1.35);
		\coordinate (w2) at (1.55,-0.42);
		\coordinate (w3) at (0,-1.35);
		\coordinate (w4) at (-1.55,-0.42);
		\coordinate (w5) at (-1.05,1.35);
		
		\coordinate (b) at (0,0);
		
		\draw[blue] (t)--(u1);
		\draw[blue] (t)--(u2);
		\draw[blue] (t)--(u5);
		\draw[blue] (t) .. controls (2.8,3.8) and (3.1,0.0) .. (u3);
		\draw[blue] (t) .. controls (-2.8,3.8) and (-3.1,0.0) .. (u4);
		
		\draw[blue] (u1)--(u2)--(u3)--(u4)--(u5)--cycle;
		
		\draw[blue] (w1)--(w2)--(w3)--(w4)--(w5)--cycle;
		
		\draw[blue] (u1)--(w1);
		\draw[blue] (u1)--(w5);
		\draw[blue] (u2)--(w1);
		\draw[blue] (u2)--(w2);
		\draw[blue] (u3)--(w2);
		\draw[blue] (u3)--(w3);
		\draw[blue] (u4)--(w3);
		\draw[blue] (u4)--(w4);
		\draw[blue] (u5)--(w4);
		\draw[blue] (u5)--(w5);
		
		\draw[blue] (b)--(w1);
		\draw[blue] (b)--(w2);
		\draw[blue] (b)--(w3);
		\draw[blue] (b)--(w4);
		\draw[blue] (b)--(w5);
		
		\foreach \v in {t,b,u1,u2,u3,u4,u5,w1,w2,w3,w4,w5}
		\fill (\v) circle (2.2pt);
		
		\node[above=2pt] at (t) {$t$};
		\node[below=2pt] at (u1) {$u_1$};
		\node[right=2pt] at (u2) {$u_2$};
		\node[right=2pt] at (u3) {$u_3$};
		\node[left=2pt] at (u4) {$u_4$};
		\node[left=2pt] at (u5) {$u_5$};
		
		\node[right=2pt] at (w1) {$w_1$};
		\node[right=2pt] at (w2) {$w_2$};
		\node[below=2pt] at (w3) {$w_3$};
		\node[left=2pt] at (w4) {$w_4$};
		\node[left=2pt] at (w5) {$w_5$};
		
		\node[above=3pt] at (b) {$b$};
		
	\end{tikzpicture}
	\caption{The icosahedral graph.}
	\label{fig:icosahedral}
\end{figure}

A graph \(G\) is called an \textit{icosahedral graph} (see~\autoref{fig:icosahedral}) if its vertex set is
\[
V(G)=\{t,b\}\cup\{u_i,w_i:1\leq i\leq 5\},
\]
and its edge set is
\[
E(G)=\{tu_i,bw_i,u_iu_{i+1},w_iw_{i+1},
u_iw_i,u_iw_{i-1}:1\leq i\leq 5\},
\]
where the subscripts are taken modulo \(5\).

The following characterization is due to Gardiner~\cite[Lemma 9]{gardiner1978}; see also Devillers et al.~\cite[Lemma 5.13]{devillers2020}.

\begin{lemma}[\cite{devillers2020}]
	\label{lem:locally-c5}
	Let $F$ be a connected graph such that $F[N_F(x)]\cong C_5$
	for every $x\in V(F)$. Then $F$ is isomorphic to the icosahedral graph.
\end{lemma}

 Finally, we consider the complement of the icosahedral graph.
 
\begin{lemma}
	\label{lem:icosahedron-complement}
	The complement of the icosahedral graph is perfectly divisible.
\end{lemma}
\begin{proof}
	Let $\mathcal I$ be the graph with
	$V(\mathcal I)=\{t,b\}\cup\{u_i,w_i:1\leq i\leq 5\}$
	and
	$$E(\mathcal I)=\{tu_i,bw_i,u_iu_{i+1},w_iw_{i+1},
	u_iw_i,u_iw_{i-1}:1\leq i\leq 5\},$$
	where the subscripts are taken modulo $5$. This is the
	icosahedral graph. Put $G=\overline{\mathcal I}$,
	$U=\{u_1,\ldots,u_5\}$, and $W=\{w_1,\ldots,w_5\}$.
	
	We first show that $\omega(G)=\alpha(\mathcal I)=3$.
	Indeed, $\{t,w_1,w_3\}$ is a stable set of $\mathcal I$.
	Conversely, let $S$ be a stable set of $\mathcal I$.
	If $t\in S$, then $S\cap U=\emptyset$ and
	$|S\cap(\{b\}\cup W)|\leq 2$. Similarly, if $b\in S$,
	then $S\cap W=\emptyset$ and $|S\cap U|\leq 2$.
	Suppose that $t,b\notin S$. Then
	$|S\cap U|\leq 2$ and $|S\cap W|\leq 2$.
	If $|S\cap U|=2$, by symmetry, we may assume that
	$S\cap U=\{u_1,u_3\}$. Since these two vertices are
	adjacent to $w_1,w_2,w_3,w_5$, we have
	$|S\cap W|\leq 1$, and hence $|S|\leq 3$.
	If $|S\cap U|\leq 1$, then $|S|\leq 3$ as well.
	Consequently, $\alpha(\mathcal I)=3$.
	
	Set $a_1=u_4$, $a_2=t$, $a_3=u_1$, $a_4=w_5$,
	$b_1=u_3$, $b_2=u_2$, $b_3=w_1$, and $b_4=b$.
	Let $P=\{a_1,a_2,a_3,a_4,b_1,b_2,b_3,b_4\}$
	and $Q=\{u_5,w_2,w_3,w_4\}$. Then
	$V(G)=P\mathbin{\dot\cup}Q$.
	Consider the following ordering of the vertices of
	$\mathcal I[P]$:
	$a_1,b_4,b_1,a_4,a_2,b_3,a_3,b_2$.
	The later neighborhoods with respect to this ordering are
	$N_{\mathcal I[P]}^+(a_1)=\{a_2,b_1\}$,
	$N_{\mathcal I[P]}^+(b_4)=\{a_4,b_3\}$,
	$N_{\mathcal I[P]}^+(b_1)=\{a_2,b_2\}$,
	$N_{\mathcal I[P]}^+(a_4)=\{a_3,b_3\}$,
	$N_{\mathcal I[P]}^+(a_2)=\{a_3,b_2\}$,
	$N_{\mathcal I[P]}^+(b_3)=\{a_3,b_2\}$,
	$N_{\mathcal I[P]}^+(a_3)=\{b_2\}$, and
	$N_{\mathcal I[P]}^+(b_2)=\emptyset$.
	Each of these neighborhoods is a clique. Hence this ordering
	is a perfect elimination ordering of $\mathcal I[P]$.
	By Lemma~\ref{lem:chordal-peo}, $\mathcal I[P]$ is chordal
	and hence perfect. Since perfect graphs are closed under
	complementation~\cite{lovasz1972}, $G[P]$ is perfect.
	Moreover, $\mathcal I[Q]$ is the path
	$w_2-w_3-w_4-u_5$. Hence $G[Q]\cong P_4$ and
	$\omega(G[Q])=2$. In particular, $G[Q]$ is triangle-free.
	
	We now show that every nonempty induced subgraph of $G$
	has a perfect division. Let $X$ be a nonempty subset of
	$V(G)$ and put $H=G[X]$. If $\omega(H)=3$, then
	$H[P\cap X]$ is perfect, while
	$\omega(H[Q\cap X])\leq 2<3$. Thus
	$(P\cap X,Q\cap X)$ is a perfect division of $H$.
	Suppose next that $\omega(H)\leq 2$. Then $H$ is
	triangle-free. We first show that $G$ contains no induced
	odd hole of length at least seven. By vertex-transitivity,
	it suffices to consider an induced cycle of length $k\geq 7$
	containing $t$. The vertices of $G$ nonadjacent to $t$
	are precisely the vertices of $U$, and the two neighbors
	of $t$ on this cycle belong to $\{b,w_1,\ldots,w_5\}$.
	The other $k-3$ vertices induce a path in $G[U]\cong C_5$.
	Since $C_5$ contains no  $P_5$, we have $k-3\leq 4$,
	and hence $k\leq 7$. If $k=7$, the four vertices of $U$
	on the cycle induce a $P_4$, and each of the two neighbors
	of $t$ on the cycle must be adjacent to exactly one of
	these four vertices. This is impossible, since $b$ is
	adjacent in $G$ to all five vertices of $U$, and each $w_i$
	is adjacent in $G$ to three vertices of $U$, so it is
	adjacent to at least two of any four vertices of $U$.
	Therefore, $G$ contains no  odd hole of length
	at least seven. Moreover, an odd antihole of length at
	least seven contains a triangle. Consequently, no
	triangle-free induced subgraph of $G$ contains such
	an antihole.

We next determine the holes of length five in $G$.
They are precisely the twelve sets $N_{\mathcal I}(x)$,
where $x\in V(\mathcal I)$. Indeed,
$N_{\mathcal I}(t)=U$, $N_{\mathcal I}(b)=W$,
$N_{\mathcal I}(u_i)=\{t,u_{i-1},u_{i+1},w_{i-1},w_i\}$,
and $N_{\mathcal I}(w_i)=\{b,w_{i-1},w_{i+1},u_i,u_{i+1}\}$
for $1\leq i\leq 5$.
To see this, consider a hole of length five containing $t$.
It has the form $t-p-u_i-u_j-q-t$, where
$p,q\in\{b,w_1,\ldots,w_5\}$ and
$u_iu_j\in E(G[U])$. By the adjacency description,
the only possibilities are
$tw_1u_3u_1w_2t$, $tw_4u_1u_4w_5t$,
$tw_2u_4u_2w_3t$, $tw_1u_5u_2w_5t$, and
$tw_3u_5u_3w_4t$. Since $\mathcal I$ is vertex-transitive,
every vertex belongs to exactly five holes of length five.
Counting incidences between vertices and holes of length
five shows that there are exactly twelve such holes,
namely, the sets listed above.

Moreover, for distinct $x,y\in V(\mathcal I)$, their
distance is $1$, $2$, or $3$. By the symmetries of
$\mathcal I$, we may assume that $(x,y)$ is
$(t,u_1)$, $(t,w_1)$, or $(t,b)$, respectively.
In these three cases, the union
$N_{\mathcal I}(x)\cup N_{\mathcal I}(y)$ contains,
respectively, the following stable sets of size three
in $\mathcal I$:
$\{u_2,u_4,w_5\}$, $\{u_2,u_5,b\}$, and
$\{u_2,u_5,w_3\}$.
Consequently, the union of the vertex sets of any two
distinct holes of length five in $G$ contains a triangle.
It follows that every triangle-free induced subgraph of
$G$ contains at most one hole of length five.

If $H$ is perfect, then $(V(H),\emptyset)$ is a perfect
division. Otherwise, by Lemma~\ref{lem:spgt}, $H$
contains an odd hole or an odd antihole. By the preceding
arguments, this must be a hole of length five, which is
the unique hole of length five in $H$. Choose a vertex
$v$ of this hole of length five. Then $H-v$ contains
neither an odd hole nor an odd antihole, and hence is
perfect by Lemma~\ref{lem:spgt}. Since $\omega(H)=2$,
the partition $(X\setminus\{v\},\{v\})$ is a perfect
division of $H$. Thus every nonempty induced subgraph
of $G$ admits a perfect division, and $G$ is perfectly
divisible. This proves Lemma~\ref{lem:icosahedron-complement}.
\end{proof}

	\section{Proof of Main Theorems}\label{sec3}
	
	In this section, we prove Theorems~\ref{thm:main} and~\ref{thm:codart}.

\begin{proof}[\bf Proof of Theorem~\ref{thm:main}]
	Let $G$ be a $(P_5,J)$-free MNPD graph.
	Then \(G\) is connected by Observation~\ref{obs:connected}.
	By Lemma~\ref{lem:holeexists}, $G$ contains a hole $A=v_1v_2v_3v_4v_5v_1$ of length five with $D:=M(A)\ne\emptyset$. Define $B=\{x\in N(A):N(x)\cap D\ne\emptyset\}$ and $C=N(A)\setminus B$. These sets partition $V(G)$ as $A\cup B\cup C\cup D$. By definition, $D$ is anticomplete to $A\cup C$. Connectedness ensures $B\ne\emptyset$. For brevity, set $N_A(x)=N(x)\cap A$.
	
	\setcounter{claim}{0}
	\begin{claim}\label{claim:1}
		For every $b\in B$, $|N_A(b)|=3$ and
		$N_A(b)\notin\bigl\{\{v_i,v_{i+1},v_{i+2}\}:i\in\mathbb Z_5\bigr\}$.
	\end{claim}
	
	\begin{proof}
		Let $x\in B$, and choose $d\in D$ such that
		$xd\in E(G)$. Since $D=M(A)$, $d$ is anticomplete to $A$.
		If $|N_A(x)|=1$, then, by symmetry, we may assume that
		$N_A(x)=\{v_1\}$. Hence
		$\mathbf{P}(d,x,v_1,v_2,v_3)$ is a $P_5$,
		a contradiction.
		Suppose that $|N_A(x)|=2$. If the two neighbors are consecutive,
		we may assume that $N_A(x)=\{v_1,v_2\}$. Then
		$\mathbf{P}(d,x,v_2,v_3,v_4)$ is a $P_5$,
		a contradiction. Otherwise, we may assume that
		$N_A(x)=\{v_1,v_3\}$. Then
		$\mathbf{P}(d,x,v_3,v_4,v_5)$ is a $P_5$,
		again a contradiction.
		Next, suppose that $|N_A(x)|\geq 4$, or that
		$|N_A(x)|=3$ and its three vertices are consecutive.
		Then $N_A(x)$ contains three consecutive vertices
		$v_i,v_{i+1},v_{i+2}$. Consequently,
		$\gD(x;v_i-v_{i+1}-v_{i+2};d)$ is a \(J\),
		a contradiction.
		Therefore, $|N_A(x)|=3$, and its three neighbors are
		not consecutive on $A$.
		This proves Claim~\ref{claim:1}.
		\end{proof}
	By symmetry, the possible
	neighborhoods of $x$ in $A$ are precisely
	\[
	\begin{aligned}
		T_1&=\{v_1,v_2,v_4\},\quad
		T_2=\{v_1,v_3,v_4\},\quad
		T_3=\{v_1,v_3,v_5\},\\
		T_4&=\{v_2,v_3,v_5\},\quad
		T_5=\{v_2,v_4,v_5\}.
	\end{aligned}
	\]
	Each of these sets contains two consecutive vertices of $A$.
	Hence $x$ and these two vertices induce a triangle, and
	thus $\omega(G)\geq 3$.

	\begin{claim}\label{claim:2}
		For every $x,y\in B$, if $xy\notin E(G)$, then
		$N_D(x)=N_D(y)$.
	\end{claim}
	
	\begin{proof}
		Suppose, for a contradiction, that
		$N_D(x)\neq N_D(y)$.
		Since $xy\notin E(G)$, choose $d\in D$ such that
		$xd\in E(G)$ and $yd\notin E(G)$.
		By Claim~\ref{claim:1} and  the  symmetry of $A$, we may assume
		that $N_A(x)=T_1=\{v_1,v_2,v_4\}.$ We distinguish three cases according to
		$|N_A(x)\cap N_A(y)|$.
		If $|N_A(x)\cap N_A(y)|=3,$ then $N_A(y)=T_1$, and
		$\gD(v_2;x-v_1-y;v_3)$ is a \(J\),
		a contradiction;
		If $|N_A(x)\cap N_A(y)|=2,$ then $N_A(y)\in\{T_2,T_5\}$.
     	By the  symmetry of $A$,
		we may assume that $N_A(y)=T_2$.
		Then $\mathbf{P}(d,x,v_1,y,v_3)$ is a $P_5$,
		a contradiction;
		If $|N_A(x)\cap N_A(y)|=1,$ then $N_A(y)\in\{T_3,T_4\}$.
		Again, 	by the  symmetry of $A$,
		we may assume that $N_A(y)=T_3$.
		Then $\mathbf{P}(d,x,v_1,y,v_3)$ is an induced $P_5$,
		a contradiction.
		Thus all possible cases lead to a contradiction.
		Therefore, $N_D(x)=N_D(y)$.
		This proves Claim~\ref{claim:2}.
	\end{proof}
	
	\begin{claim}\label{claim:3}
		For every $x,y\in B$, if $xy\in E(G)$, then
		$N_D(x)=N_D(y)$.
	\end{claim}
	
	\begin{proof}
		Suppose, for a contradiction, that
		$N_D(x)\neq N_D(y)$.
		Since $xy\in E(G)$, after interchanging $x$ and $y$
		if necessary, we may choose $d\in D$ such that
		$xd\in E(G)$ and $yd\notin E(G)$.
		By Claim~\ref{claim:1} and 	by the  symmetry of $A$, we may assume
		that $N_A(x)=T_1=\{v_1,v_2,v_4\}$.
		We distinguish three cases according to
		$|N_A(x)\cap N_A(y)|$.
		If $|N_A(x)\cap N_A(y)|=3,$ then $N_A(y)=T_1$, and
		$\gD(x;v_1-y-v_4;d)$ is a \(J\),
		a contradiction;
		If $|N_A(x)\cap N_A(y)|=2,$ then $N_A(y)\in\{T_2,T_5\}$.
		By the  symmetry of $A$,
		we may assume that $N_A(y)=T_2$.
		Then $\gD(v_1;v_2-x-y;v_5)$ is a \(J\),
		a contradiction;
		If $|N_A(x)\cap N_A(y)|=1,$ then $N_A(y)\in\{T_3,T_4\}$.
		Again, 	by the  symmetry of $A$,
		we may assume that $N_A(y)=T_3$.
		Then $\gD(x;v_2-v_1-y;v_4)$ is a \(J\),
		a contradiction;
		Thus all possible cases lead to a contradiction.
		Therefore, $N_D(x)=N_D(y)$.
		This proves Claim~\ref{claim:3}.
	\end{proof}
	
	By Claims~\ref{claim:2} and~\ref{claim:3},
	$N_D(x)=N_D(y)$ for all $x,y\in B$.
	Hence $\exists\,\emptyset\neq S\subseteq D$
	such that $\forall x\in B,\ N(x)\cap D=S$.
	
	\begin{claim}\label{claim:4}
		
		The set \(M(A)\) is a clique and is complete to $B$.
		
	\end{claim}
	
	\begin{proof}
		By Claims~\ref{claim:2} and~\ref{claim:3}, there exists
		$\emptyset\neq S\subseteq D$ such that
		$N_D(b)=S$ for every $b\in B$.
		We first show that $S=D$. Suppose that
		$D\setminus S\neq\emptyset$.
		If $uz\in E(G)$ for some
		$u\in S$ and $z\in D\setminus S$, choose $b\in B$.
		By Claim~\ref{claim:1} and 	 the  symmetry of $A$, assume that
		$N_A(b)=T_1=\{v_1,v_2,v_4\}$.
		Then $\mathbf{P}(z,u,b,v_1,v_5)$ is a $P_5$,
		a contradiction. Hence $S$ and $D\setminus S$
		are anticomplete.
		Moreover, $D\setminus S$ is anticomplete to
		$A\cup B\cup C$, contradicting the connectedness of $G$.
		Thus $S=D$, and consequently $D$ is complete to $B$.
		It remains to show that $D$ is a clique.
		Suppose that $G[D]$ contains a $P_3$,
		say $u_1-u_2-u_3$.
		For any $b\in B$ and $v\in N_A(b)$,
		$\gD(b;u_1-u_2-u_3;v)$ is a \(J\),
		a contradiction. Hence $G[D]$ is $P_3$-free,
		and therefore each component of $G[D]$ is a clique.
	If $|D|=1$, then $D$ is trivially a clique.
	Otherwise, since $D$ is complete to $B$ and
	anticomplete to $A\cup C$, $D$ is a homogeneous set.
	By Lemma~2.9, $D$ is a clique.
		This proves Claim~\ref{claim:4}.
	\end{proof}
	
	\begin{claim}\label{claim:5}
		For every $x,y\in B$, if $xy\in E(G)$, then
		$N_A(x)=N_A(y)$.
	\end{claim}
	
	\begin{proof}
		Suppose, for a contradiction, that
		$xy\in E(G)$ and $N_A(x)\neq N_A(y)$.
		By Claim~\ref{claim:1} and 	 the  symmetry of $A$, we may assume
		that $N_A(x)=T_1=\{v_1,v_2,v_4\}.$ We distinguish two cases according to
		$|N_A(x)\cap N_A(y)|$.
		If $|N_A(x)\cap N_A(y)|=2$, then $N_A(y)\in\{T_2,T_5\}$.
		By the reflection symmetry of $A$ fixing $T_1$,
		we may assume that $N_A(y)=T_2$.
		Then $\gD(v_1;v_2-x-y;v_5)$ is a \(J\),
		a contradiction.
		If $|N_A(x)\cap N_A(y)|=1,$ then $N_A(y)\in\{T_3,T_4\}$.
		Again, by  the  symmetry of $A$,
		we may assume that $N_A(y)=T_3$.
		Then $\gD(x;v_2-v_1-y;v_4)$ is a \(J\),
		a contradiction.
		Thus all possible cases lead to a contradiction. 
		Therefore, $N_A(x)=N_A(y)$.
		This proves Claim~\ref{claim:5}.
	\end{proof}
	
	By Claim~\ref{claim:5}, every induced $P_3$ in $G[B]$
	has the same $A$-neighborhood at all its vertices.
	Suppose, for a contradiction, that $x-y-z$ is a
	 $P_3$ in $G[B]$.
	Then $N_A(x)=N_A(y)=N_A(z).$ By cyclic symmetry, we may assume that this common
	neighborhood is $T_1$.
	Then $\gD(v_1;x-y-z;v_5)$ is a \(J\),
	a contradiction.
	Hence $G[B]$ is $P_3$-free, and every connected component
	of $G[B]$ is a clique.
	
	\begin{claim}\label{claim:6}
		
	For every pair of distinct vertices $x,y\in B$,
	if $xy\notin E(G)$, then
	$N_A(x)\cap N_A(y)=\{v_i,v_j\}$,
	where $v_i$ and $v_j$ are nonconsecutive on $A$.
	\end{claim}
	
	\begin{proof}
		Let $x,y\in B$ with $xy\notin E(G)$.
		By Claim~\ref{claim:1} and cyclic symmetry, we may assume
		that $N_A(x)=T_1=\{v_1,v_2,v_4\}.$ We distinguish three cases according to
		$|N_A(x)\cap N_A(y)|$.
		If $|N_A(x)\cap N_A(y)|=3,$ then $N_A(y)=T_1$, and
		$\gD(v_2;x-v_1-y;v_3)$ is a \(J\),
		a contradiction.
		If $|N_A(x)\cap N_A(y)|=1,$ then $N_A(y)\in\{T_3,T_4\}$.
		By the  symmetry of $A$,
		we may assume that $N_A(y)=T_3$.
		Then $\mathbf{P}(v_5,y,v_3,v_2,x)$ is a $P_5$,
		a contradiction.
		Therefore, $|N_A(x)\cap N_A(y)|=2.$ By Claim~\ref{claim:1}, we have
		$N_A(y)\in\{T_2,T_5\}$.
		In either case, the two common neighbors of $x$
		and $y$ are nonconsecutive on $A$.
		This proves Claim~\ref{claim:6}.
	\end{proof}
	
	By Claims~\ref{claim:5} and~\ref{claim:6},
	every component of $G[B]$ is a clique, and all its
	vertices have the same type $T_i$.
	Moreover, the types of any two distinct components
	are consecutive in the cycle
	$T_1-T_2-T_3-T_4-T_5-T_1$.
	Since this cycle contains no triangle, $G[B]$
	has at most two components.
	Suppose first that $G[B]$ is connected.
	Then $B$ is a clique. Since $D\neq\emptyset$ and
	$D$ is anticomplete to $A\cup C$, $B$ is a clique
	cutset, contrary to Lemma~\ref{lem:cutset}.
	Thus $G[B]$ has exactly two components, say
	$B_1$ and $B_2$. Both are nonempty cliques and
	are anticomplete to each other.
	By the  symmetry of $A$, we may assume that $B_1$
	has type $T_1$. Consequently, $B_2$ has type
	$T_2$ or $T_5$.
	Suppose that $C=\emptyset$.
	Since $D$ is a clique and is complete to $B$,
	$G[D\cup B]$ is the join of $D$ and the disjoint
	union of the two cliques $B_1$ and $B_2$.
	Hence $G[D\cup B]$ is perfect.
	Moreover, $\omega(A)=2<\omega(G)$ by
	Claim~\ref{claim:1}.
	Thus $(D\cup B,A)$ is a perfect division of $G$,
	a contradiction. Therefore, $C\neq\emptyset$.
	Fix $b\in B_1$ and $d\in D$ such that
	$N_A(b)=T_1$ and $bd\in E(G)$.

	\begin{claim}\label{claim:7}
		For every $c\in C$, we have $|N_A(c)|\in\{2,3\}$.
	\end{claim}
	
	\begin{proof}
		Let $c\in C$. Since $C\subseteq N(A)$, we have
		$|N_A(c)|\geq 1$. Suppose, for a contradiction, that
		$|N_A(c)|\notin\{2,3\}$. Thus
		$|N_A(c)|\in\{1,4,5\}$. We distinguish three cases
		according to $|N_A(c)|$.
		If $|N_A(c)|=1$., then 	by the  symmetry of $A$, we may assume that
		$N_A(c)=\{v_1\}$. Then $\mathbf{P}(c,v_1,v_2,v_3,v_4)$
		is a $P_5$, a contradiction.
		If $|N_A(c)|=5$, then $N_A(c)=A$. If $bc\notin E(G)$, then
		$\mathbf{P}(v_3,c,v_1,b,d)$ is a $P_5$, a contradiction.
		If $bc\in E(G)$, then
		$\gD(c;v_5-v_1-b;v_3)$ is a \(J\),
		again a contradiction.
		
		Suppose now that $|N_A(c)|=4$.
		Recall that $N_A(b)=T_1=\{v_1,v_2,v_4\}$ and
		$bd\in E(G)$. We distinguish two cases according to
		$|N_A(b)\cap N_A(c)|$.
		If $|N_A(b)\cap N_A(c)|=3$, then
		$N_A(c)\in\{\{v_1,v_2,v_3,v_4\},
		\{v_1,v_2,v_4,v_5\}\}$. By the  symmetry
		of $A$ , we may assume that
		$N_A(c)=\{v_1,v_2,v_3,v_4\}$. If
		$bc\notin E(G)$, then
		$\gD(v_1;b-v_2-c;v_5)$ is a \(J\).
		If $bc\in E(G)$, then
		$\gD(b;v_1-c-v_4;d)$ is a \(J\).
		Both cases yield a contradiction.
		If $|N_A(b)\cap N_A(c)|=2$, then
		$N_A(c)\in
		\{\{v_1,v_2,v_3,v_5\},\allowbreak
		\{v_1,v_3,v_4,v_5\},\allowbreak
		\{v_2,v_3,v_4,v_5\}\}$.
		By the  symmetry  of $A$ , we may assume that
		$N_A(c)\in\{\{v_1,v_2,v_3,v_5\},
		\{v_1,v_3,v_4,v_5\}\}$. If $bc\notin E(G)$,
		then $\mathbf{P}(v_3,c,v_1,b,d)$ is a $P_5$,
		a contradiction. If $bc\in E(G)$ and
		$N_A(c)=\{v_1,v_2,v_3,v_5\}$, then
		$\gD(c;v_5-v_1-b;v_3)$ is a \(J\).
		If $bc\in E(G)$ and
		$N_A(c)=\{v_1,v_3,v_4,v_5\}$, then
		$\gD(b;v_2-v_1-c;d)$ is a \(J\).
	Thus all possible cases lead to a contradiction.
	Therefore, $|N_A(c)|\in\{2,3\}$.
	This proves Claim~\ref{claim:7}.
	\end{proof}

	\begin{claim}\label{claim:8}
		For every $c\in C$, if $|N_A(c)|=2$, then
		$N_A(c)\in\{\{v_1,v_4\},\{v_2,v_4\},\{v_3,v_5\}\}$.
	\end{claim}
	
	\begin{proof}
		Let $c\in C$ with $|N_A(c)|=2$. We distinguish two
		cases according to whether the two neighbors of $c$
		on $A$ are consecutive.
		Suppose first that the two neighbors
		of $c$ on $A$ are consecutive. By cyclic symmetry, we may
		assume that $N_A(c)=\{v_1,v_2\}$. Hence
		$\mathbf{P}(c,v_1,v_5,v_4,v_3)$ is a $P_5$,
		a contradiction.
		Suppose now that the two neighbors
		of $c$ on $A$ are nonconsecutive. Then
		$N_A(c)\in\{\{v_1,v_3\},\allowbreak
		\{v_1,v_4\},\allowbreak
		\{v_2,v_4\},\allowbreak
		\{v_2,v_5\},\allowbreak
		\{v_3,v_5\}\}$.
		Recall that $N_A(b)=T_1=\{v_1,v_2,v_4\}$ and
		$bd\in E(G)$. By the  symmetry of $A$
		, it suffices to consider
		$N_A(c)\in\{\{v_1,v_3\},\allowbreak
		\{v_1,v_4\},\allowbreak
		\{v_3,v_5\}\}$.
		
		If $N_A(c)=\{v_1,v_3\}$ and $bc\notin E(G)$,
		then $\mathbf{P}(d,b,v_1,c,v_3)$ is a $P_5$,
		a contradiction. If $bc\in E(G)$, then
		$\gD(b;v_2-v_1-c;v_4)$ is a \(J\),
		again a contradiction.
		If $N_A(c)=\{v_1,v_4\}$ and $bc\in E(G)$,
		then $\gD(v_1;v_2-b-c;v_5)$ is a \(J\),
		a contradiction. Hence $bc\notin E(G)$.
		Finally, if $N_A(c)=\{v_3,v_5\}$ and
		$bc\notin E(G)$, then
		$\mathbf{P}(v_1,b,v_4,v_3,c)$ is a $P_5$,
		a contradiction. Hence $bc\in E(G)$.
		Therefore, the only possible two-neighbor types in $C$
		are $\{v_1,v_4\}$, $\{v_2,v_4\}$, and $\{v_3,v_5\}$.
		Moreover, vertices of the first two types are
		anticomplete to $b$, whereas vertices of type
		$\{v_3,v_5\}$ are adjacent to $b$.
		This proves Claim~\ref{claim:8}.
	\end{proof}

	\begin{claim}\label{claim:9}
		For every $c\in C$, if $|N_A(c)|=3$, then
		there exists $i\in\mathbb{Z}_5$ such that
		$N_A(c)=\{v_i,v_{i+1},v_{i+2}\}$.
	\end{claim}
	
	\begin{proof}
		Suppose, for a contradiction, that $c\in C$ has three
		nonconsecutive neighbors in $A$. Then
		$N_A(c)\in\{\{v_1,v_2,v_4\},\allowbreak
		\{v_1,v_3,v_4\},\allowbreak
		\{v_1,v_3,v_5\},\allowbreak
		\{v_2,v_3,v_5\},\allowbreak
		\{v_2,v_4,v_5\}\}$.
		Recall that $N_A(b)=T_1=\{v_1,v_2,v_4\}$
		and $bd\in E(G)$. We distinguish three cases
		according to $|N_A(b)\cap N_A(c)|$.
		Suppose first that
		$|N_A(b)\cap N_A(c)|=3$. Then
		$N_A(c)=\{v_1,v_2,v_4\}$.
		If $bc\notin E(G)$, then
		$\gD(v_2;b-v_1-c;v_3)$ is a \(J\).
		If $bc\in E(G)$, then
		$\gD(b;v_1-c-v_4;d)$ is a \(J\).
		Both cases yield a contradiction.
		Suppose next that
		$|N_A(b)\cap N_A(c)|=2$. Then
		$N_A(c)\in\{\{v_1,v_3,v_4\},\allowbreak
		\{v_2,v_4,v_5\}\}$. By the  symmetry  of $A$
		 ,
		we may assume that $N_A(c)=\{v_1,v_3,v_4\}$.
		If $bc\notin E(G)$, then
		$\mathbf{P}(v_3,c,v_1,b,d)$ is a $P_5$.
		If $bc\in E(G)$, then
		$\gD(v_1;v_2-b-c;v_5)$ is a \(J\).
		Both cases yield a contradiction.
		Suppose now that
		$|N_A(b)\cap N_A(c)|=1$. Then
		$N_A(c)\in\{\{v_1,v_3,v_5\},\allowbreak
		\{v_2,v_3,v_5\}\}$. Again, by the  symmetry  of $A$, we may assume that
		$N_A(c)=\{v_1,v_3,v_5\}$.
		If $bc\notin E(G)$, then
		$\mathbf{P}(v_3,c,v_1,b,d)$ is a $P_5$.
		If $bc\in E(G)$, then
		$\gD(b;v_2-v_1-c;v_4)$ is a \(J\).
	Thus all possible cases lead to a contradiction.
	Therefore, there exists $i\in\mathbb Z_5$ such that
	$N_A(c)=\{v_i,v_{i+1},v_{i+2}\}$.
	This proves Claim~\ref{claim:9}.
	\end{proof}
	
	For each $I\subseteq\{1,2,3,4,5\}$, define
	$C_I=\{c\in C:N_A(c)=\{v_i:i\in I\}\}$.
	By Claims~\ref{claim:7}--\ref{claim:9}, we have
	\[
	C=C_{14}\cup C_{24}\cup C_{35}\cup
	C_{123}\cup C_{125}\cup C_{145}\cup C_{234}\cup C_{345},
	\]
	where these eight sets are pairwise disjoint.
	
	\begin{claim}\label{claim:10}
		Assume that $N_A(B_1)=T_1$. Then, for every $b\in B_1$,
		$N_C(b)=C_{35}\cup C_{123}\cup C_{125}\cup C_{345}$.
	\end{claim}
	
	\begin{proof}
		Let $b\in B_1$ and $c\in C$, and choose $d\in D$.
		Then $N_A(b)=T_1=\{v_1,v_2,v_4\}$,
		$bd\in E(G)$, and $cd\notin E(G)$.
		By Claims~\ref{claim:7}--\ref{claim:9},
		$c$ belongs to one of the eight types.
		By the  symmetry  of $A$,
		it suffices to consider the following cases.
		If $c\in C_{14}\cup C_{24}$ and $bc\in E(G)$,
		then, by the  symmetry  of $A$, we may assume that $c\in C_{14}$.
		Hence $\gD(v_1;v_2-b-c;v_5)$ is a \(J\),
		a contradiction.
		If
		$c\in C_{123}\cup C_{125}$ and $bc\notin E(G)$,
		then, by symmetry, we may assume that $c\in C_{123}$.
		Hence $\gD(v_1;b-v_2-c;v_5)$ is a \(J\),
		a contradiction.
		If $c\in C_{145}\cup C_{234}$ and $bc\in E(G)$,
		then, by symmetry, we may assume that $c\in C_{145}$.
		Hence $\gD(b;v_2-v_1-c;d)$ is a \(J\),
		a contradiction.
		If $c\in C_{35}$ and $bc\notin E(G)$, then
		$\mathbf{P}(v_1,b,v_4,v_3,c)$ is a $P_5$,
		a contradiction.
		If $c\in C_{345}$ and $bc\notin E(G)$, then
		$\mathbf{P}(v_3,c,v_5,v_1,b)$ is a $P_5$,
		again a contradiction.
		
		Thus all forbidden adjacency possibilities are excluded.
		Therefore, $N_C(b)=C_{35}\cup C_{123}\cup C_{125}\cup C_{345}.$ Since $b\in B_1$ is arbitrary, the result holds
		for every $b\in B_1$.
		This proves Claim~\ref{claim:10}.
	\end{proof}

	\begin{claim}\label{claim:11}
		Each of $C_{123}$, $C_{125}$, $C_{145}$,
		$C_{234}$, and $C_{345}$ is a clique.
	\end{claim}
	
	\begin{proof}
		Suppose, for a contradiction, that there exist distinct
		$x,y\in C_i$ such that $xy\notin E(G)$, where
		$i\in\{123,125,145,234,345\}$.
		If $i=123$, then
		$N_A(x)=N_A(y)=\{v_1,v_2,v_3\}$.
		Consequently,  $\gD(v_3;x-v_2-y;v_4)$
		is a \(J\), a contradiction.
		If $i=125$, then
		$N_A(x)=N_A(y)=\{v_1,v_2,v_5\}$.
		Consequently,  $\gD(v_5;x-v_1-y;v_4)$
		is a \(J\), a contradiction.
		If $i=145$, then
		$N_A(x)=N_A(y)=\{v_1,v_4,v_5\}$.
		Consequently,  $\gD(v_4;x-v_5-y;v_3)$
		is a \(J\), a contradiction.
		If $i=234$, then
		$N_A(x)=N_A(y)=\{v_2,v_3,v_4\}$.
		Consequently,  $\gD(v_2;x-v_3-y;v_1)$
		is a \(J\), a contradiction.
		Finally, if $i=345$, then
		$N_A(x)=N_A(y)=\{v_3,v_4,v_5\}$.
		Consequently,  $\gD(v_5;x-v_4-y;v_1)$
		is a \(J\), again a contradiction.
		Therefore, $G[C_i]$ is a clique for every
		$i\in\{123,125,145,234,345\}$.
		This proves Claim~\ref{claim:11}.
	\end{proof}

	\begin{claim}\label{claim:12}
		Let $C=
		\{C_I:I\in\{14,24,35,123,125,145,234,345\}\}$, and let $\mathcal{P}$ consist of the following pairs:
		\[
		\begin{aligned}
			\mathcal{P}=\{&
			\{C_{14},C_{35}\},
			\{C_{14},C_{125}\},
			\{C_{14},C_{345}\},\\
			&
			\{C_{24},C_{35}\},
			\{C_{24},C_{123}\},
			\{C_{24},C_{345}\},\\
			&
			\{C_{35},C_{145}\},
			\{C_{35},C_{234}\},
			\{C_{123},C_{125}\},\\
			&
			\{C_{123},C_{234}\},
			\{C_{125},C_{145}\},
			\{C_{145},C_{345}\},\\
			&
			\{C_{234},C_{345}\}\}.
		\end{aligned}
		\]
		For every pair of distinct $C_I,C_J\in\mathcal{C}$ and
		every $x\in C_I$, $y\in C_J$, we have
		$xy\in E(G)$ if and only if
		$\{C_I,C_J\}\in\mathcal{P}$.
	\end{claim}
	
	\begin{proof}
		Let $x\in C_I$ and $y\in C_J$, where $I\neq J$.
		Choose $b\in B_1$ and $d\in D$. By
		Claims~\ref{claim:7}--\ref{claim:9},
		$N_A(x)$ and $N_A(y)$ are determined. Moreover,
		by Claim~\ref{claim:10}, $bx\in E(G)$ if and only
		if $I\in\{35,123,125,345\}$, and $by\in E(G)$
		if and only if $J\in\{35,123,125,345\}$.
		Also, $dx,dy\notin E(G)$.
		The possible types of vertices in $C$ are $C_{14},\ C_{24},\ C_{35},\ C_{123},\ C_{125},\ C_{145},\ C_{234},\ C_{345}.$
		Since $I\neq J$ and adjacency is symmetric, there
		are exactly $\binom{8}{2}=28$ pairs of distinct
		types to consider. We discuss all these 28 cases
		explicitly, without using symmetry to reduce the
		number of cases. (See \autoref{tab:claim12})

		\begingroup
		\scriptsize
		\setlength{\tabcolsep}{4pt}
		\renewcommand{\arraystretch}{1.05}
		
		\captionof{table}{Forbidden subgraphs arising from all 28 pairs of distinct $C$-types.}
		\label{tab:claim12}
		
		\par\smallskip
		\noindent\makebox[\linewidth][c]{%
			\begin{tabular}{@{}ccll@{}}
				\hline
				Case & $(I,J)$ & Condition & Forbidden subgraph\\
				\hline
				1  & $(14,24)$
				& $xy\in E(G)$
				& $\mathbf{P}(d,b,v_1,x,y)$\\
				
				2  & $(14,35)$
				& $xy\notin E(G)$
				& $\mathbf{P}(x,v_1,v_2,v_3,y)$\\
				
				3  & $(14,123)$
				& $xy\in E(G)$
				& $\gD(v_1;v_2-y-x;v_5)$\\
				
				4  & $(14,125)$
				& $xy\notin E(G)$
				& $\gD(v_1;v_2-y-v_5;x)$\\
				
				5  & $(14,145)$
				& $xy\in E(G)$
				& $\gD(v_1;v_5-y-x;v_2)$\\
				
				6  & $(14,234)$
				& $xy\in E(G)$
				& $\mathbf{P}(v_3,y,x,v_1,v_5)$\\
				
				7  & $(14,345)$
				& $xy\notin E(G)$
				& $\mathbf{P}(x,v_1,v_2,v_3,y)$\\
				
				8  & $(24,35)$
				& $xy\notin E(G)$
				& $\mathbf{P}(x,v_2,v_1,v_5,y)$\\
				
				9  & $(24,123)$
				& $xy\notin E(G)$
				& $\gD(v_2;v_1-y-v_3;x)$\\
				
				10 & $(24,125)$
				& $xy\in E(G)$
				& $\gD(v_2;v_1-y-x;v_3)$\\
				
				11 & $(24,145)$
				& $xy\in E(G)$
				& $\mathbf{P}(v_5,y,x,v_2,v_3)$\\
				
				12 & $(24,234)$
				& $xy\in E(G)$
				& $\gD(v_2;v_3-y-x;v_1)$\\
				
				13 & $(24,345)$
				& $xy\notin E(G)$
				& $\mathbf{P}(x,v_2,v_1,v_5,y)$\\
				
				14 & $(35,123)$
				& $xy\in E(G)$
				& $\gD(b;v_1-y-x;v_4)$\\
				
				15 & $(35,125)$
				& $xy\in E(G)$
				& $\gD(b;v_2-y-x;v_4)$\\
				
				16 & $(35,145)$
				& $xy\notin E(G)$
				& $\mathbf{P}(x,v_3,v_2,v_1,y)$\\
				
				17 & $(35,234)$
				& $xy\notin E(G)$
				& $\mathbf{P}(x,v_5,v_1,v_2,y)$\\
				
				18 & $(35,345)$
				& $xy\in E(G)$
				& $\gD(v_5;v_4-y-x;v_1)$\\
				
				19 & $(123,125)$
				& $xy\notin E(G)$
				& $\mathbf{P}(v_4,v_3,x,v_1,y)$\\
				
				20 & $(123,145)$
				& $xy\in E(G)$
				& $\gD(x;b-v_1-y;v_3)$\\
				
				21 & $(123,234)$
				& $xy\notin E(G)$
				& $\mathbf{P}(v_5,v_1,x,v_3,y)$\\
				
				22 & $(123,345)$
				& $xy\in E(G)$
				& $\gD(b;v_1-x-y;d)$\\
				
				23 & $(125,145)$
				& $xy\notin E(G)$
				& $\mathbf{P}(v_3,v_2,x,v_5,y)$\\
				
				24 & $(125,234)$
				& $xy\in E(G)$
				& $\gD(x;b-v_2-y;v_5)$\\
				
				25 & $(125,345)$
				& $xy\in E(G)$
				& $\gD(b;v_2-x-y;d)$\\
				
				26 & $(145,234)$
				& $xy\in E(G)$
				& $\mathbf{P}(v_3,y,x,v_1,b)$\\
				
				27 & $(145,345)$
				& $xy\notin E(G)$
				& $\mathbf{P}(x,v_1,v_2,v_3,y)$\\
				
				28 & $(234,345)$
				& $xy\notin E(G)$
				& $\mathbf{P}(x,v_2,v_1,v_5,y)$\\
				\hline
		\end{tabular}}
		\endgroup
		\medskip
		
		In each of the above 28 cases, the indicated
		adjacency condition produces an  $P_5$
		or an  \(J\), contradicting the assumptions
		that $G$ is $(P_5,J)$-free.
		Consequently, for every pair of distinct types
		$I,J$, the adjacency between $x\in C_I$ and
		$y\in C_J$ is uniquely determined. In particular,
		$xy\in E(G)$ if and only if
		$\{C_I,C_J\}\in\mathcal{P}$.
		This proves Claim~\ref{claim:12}.
	\end{proof}

	\begin{claim}\label{claim:13}
		For every $e\in B_2$, if $N_A(e)=T_2$, then
		$C_{24}=C_{35}=\emptyset$ and
		$N_C(e)=C_{125}\cup C_{234}\cup C_{345}$.
		If $N_A(e)=T_5$, then $C_{14}=C_{35}=\emptyset$
		and $N_C(e)=C_{123}\cup C_{145}\cup C_{345}$.
	\end{claim}
	
	\begin{proof}
		Let $b\in B_1$, $e\in B_2$, $d\in D$, and $c\in C$.
		By Claims~\ref{claim:4}--\ref{claim:6} and
		\ref{claim:10}, we have $be\notin E(G)$,
		$bd,ed\in E(G)$, $dc\notin E(G)$,
		$N_A(b)=T_1=\{v_1,v_2,v_4\}$, and
		$N_A(e)\in\{T_2,T_5\}$. Moreover, the adjacency
		between $b$ and $c$ is determined by
		Claim~\ref{claim:10}. We distinguish two cases.
		
		Suppose first that
		$N_A(e)=T_2=\{v_1,v_3,v_4\}$.
		If $c\in C_{24}$ and $ec\notin E(G)$, then
		$\mathbf{P}(d,e,v_1,v_2,c)$ is a $P_5$.
		If $ec\in E(G)$, then
		$\gD(e;v_3-v_4-c;v_1)$ is a \(J\).
		Both cases yield a contradiction. Hence
		$C_{24}=\emptyset$.
		Similarly, if $c\in C_{35}$ and $ec\notin E(G)$,
		then $\mathbf{P}(d,e,v_1,v_5,c)$ is a $P_5$.
		If $ec\in E(G)$, then
		$\gD(e;v_4-v_3-c;v_1)$ is a \(J\).
		Both cases yield a contradiction. Thus
		$C_{35}=\emptyset$.
		If $c\in C_{14}\cup C_{123}\cup C_{145}$ and
		$ec\in E(G)$, then we distinguish three cases.
		If $c\in C_{14}$, then
		$\gD(e;v_1-c-v_4;d)$ is a \(J\).
		If $c\in C_{123}$, then
		$\gD(v_1;v_2-c-e;v_5)$ is a \(J\).
		If $c\in C_{145}$, then
		$\gD(v_1;v_5-c-e;v_2)$ is a \(J\).
		All cases yield a contradiction. Hence $e$ is
		anticomplete to $C_{14}\cup C_{123}\cup C_{145}$.
		If $c\in C_{125}\cup C_{234}\cup C_{345}$ and
		$ec\notin E(G)$, then we distinguish three cases.
		If $c\in C_{125}$, then
		$\gD(v_1;v_2-c-v_5;e)$ is a \(J\).
		If $c\in C_{234}$, then
		$\mathbf{P}(d,e,v_1,v_2,c)$ is a $P_5$.
		If $c\in C_{345}$, then
		$\mathbf{P}(v_2,v_1,e,v_4,c)$ is a $P_5$.
		All cases yield a contradiction. Hence $e$ is
		complete to $C_{125}\cup C_{234}\cup C_{345}$.
		Consequently, $C_{24}=C_{35}=\emptyset$ and
		$N_C(e)=C_{125}\cup C_{234}\cup C_{345}$.
		
		Suppose now that
		$N_A(e)=T_5=\{v_2,v_4,v_5\}$. By the symmetry of $A$,
		the above arguments yields $C_{14}=C_{35}=\emptyset$ and
		$N_C(e)=C_{123}\cup C_{145}\cup C_{345}$.
		Since $e\in B_2$ is arbitrary, the required
		adjacency relations hold for every vertex of $B_2$.
		This proves Claim~\ref{claim:13}.
	\end{proof}

	\begin{claim}\label{claim:14}
		$C_{14}=C_{24}=C_{35}=\emptyset$.
	\end{claim}
	
	\begin{proof}
		Fix $e\in B_2$, and choose $b\in B_1$ and $d\in D$.
		Let $c\in C$. By Claims~\ref{claim:4} -- \ref{claim:6}
		and \ref{claim:10}, we have $be\notin E(G)$,
		$bd,ed\in E(G)$, $dc\notin E(G)$, and the adjacency
		between $b$ and $c$ is determined. Moreover,
		$N_A(b)=T_1=\{v_1,v_2,v_4\}$ and
		$N_A(e)\in\{T_2,T_5\}$. We distinguish two cases
		according to $N_A(e)$.
		
		Suppose first that
		$N_A(e)=T_2=\{v_1,v_3,v_4\}$. We consider the
		following cases according to the type of $c$.
		If $c\in C_{24}$ and $ec\notin E(G)$, then
		$\mathbf{P}(d,e,v_1,v_2,c)$ is a $P_5$. If $ec\in E(G)$,
		then $\gD(e;v_3-v_4-c;v_1)$ is a \(J\).
		Both cases yield a contradiction. Hence
		$C_{24}=\emptyset$.
		If $c\in C_{35}$ and $ec\notin E(G)$, then
		$\mathbf{P}(d,e,v_1,v_5,c)$ is a $P_5$. If $ec\in E(G)$,
		then $\gD(e;v_4-v_3-c;v_1)$ is a \(J\).
		Both cases yield a contradiction. Thus
		$C_{35}=\emptyset$.
		If $c\in C_{14}$ and $ec\in E(G)$, then
		$\gD(e;v_1-c-v_4;d)$ is a \(J\), a contradiction.
		Hence $e$ is anticomplete to $C_{14}$.
		If $c\in C_{123}$ and $ec\in E(G)$, then
		$\gD(v_1;v_2-c-e;v_5)$ is a \(J\), a contradiction.
		Hence $e$ is anticomplete to $C_{123}$.
		If $c\in C_{145}$ and $ec\in E(G)$, then
		$\gD(v_1;v_5-c-e;v_2)$ is a \(J\), a contradiction.
		Hence $e$ is anticomplete to $C_{145}$.
		If $c\in C_{125}$ and $ec\notin E(G)$, then
		$\gD(v_1;v_2-c-v_5;e)$ is a \(J\), a contradiction.
		Hence $e$ is complete to $C_{125}$.
		If $c\in C_{234}$ and $ec\notin E(G)$, then
		$\mathbf{P}(d,e,v_1,v_2,c)$ is a $P_5$, a contradiction.
		Hence $e$ is complete to $C_{234}$.
		Finally, if $c\in C_{345}$ and $ec\notin E(G)$,
		then $\mathbf{P}(v_2,v_1,e,v_4,c)$ is a $P_5$,
		a contradiction. Hence $e$ is complete to $C_{345}$.
		Consequently, $C_{24}=C_{35}=\emptyset$ and
		$N_C(e)=C_{125}\cup C_{234}\cup C_{345}$.
		
		Suppose now that
		$N_A(e)=T_5=\{v_2,v_4,v_5\}$. By the  symmetry of $A$, the above arguments yield
		$C_{14}=C_{35}=\emptyset$ and
		$N_C(e)=C_{123}\cup C_{145}\cup C_{345}$.
		This proves Claim~\ref{claim:14}.
	\end{proof}

	By Claims~\ref{claim:7}--\ref{claim:9} and
	\ref{claim:14}, define
	$V_1=\{v_1\}\cup C_{125}$,
	$V_2=\{v_2\}\cup C_{123}$,
	$V_3=\{v_3\}\cup C_{234}$,
	$V_4=\{v_4\}\cup C_{345}$, and
	$V_5=\{v_5\}\cup C_{145}$.
Then $A\cup C=\bigcup_{i=1}^5 V_i$, and each $V_i$
is a nonempty clique.

	\begin{claim}\label{claim:15}
		For every $i\in\mathbb{Z}_5$, $V_i$ is complete to
		$V_{i+1}$ and anticomplete to $V_{i+2}$.
	\end{claim}
	
	\begin{proof}
		By Claim~\ref{claim:14}, we have
		$C=C_{123}\mathbin{\cup}C_{125}
		\mathbin{\cup}C_{145}\mathbin{\cup}
		C_{234}\mathbin{\cup}C_{345}$.
		By Claim~\ref{claim:11}, each of these five
		$C$-types is a clique. Moreover, by the definition
		of these types, every vertex in $C_{125}$,
		$C_{123}$, $C_{234}$, $C_{345}$, and $C_{145}$
		is adjacent to $v_1,v_2,v_3,v_4$, and $v_5$,
		respectively. Hence $V_1,\ldots,V_5$ are pairwise
		disjoint nonempty cliques, and
		$A\cup C=\mathop{\bigcup}_{i=1}^{5}V_i$.
		By the edges of $A$, a hole of length five, and
		Claim~\ref{claim:12}, for every $i\in\mathbb{Z}_5$,
		$V_i$ is complete to $V_{i+1}$ and anticomplete
		to $V_{i+2}$. Indeed, these relations follow
		from the adjacencies between the corresponding
		singleton vertices and $C$-types. Thus, the five
		cliques $V_1,\ldots,V_5$ have the adjacency pattern
		of a hole of length five. This proves Claim~\ref{claim:15}.
	\end{proof}

	Furthermore, since $B_1$, $B_2$, and $D$ are nonempty
	cliques, we obtain a partition of $V(G)$ into eight
	nonempty cliques:
	$V(G)=V_1\mathbin{\cup}V_2\mathbin{\cup}
	V_3\mathbin{\cup}V_4\mathbin{\cup}
	V_5\mathbin{\cup}B_1\mathbin{\cup}
	B_2\mathbin{\cup}D$.
	By Claims~\ref{claim:10}--\ref{claim:14}, each of
	$B_1$ and $B_2$ is either complete or anticomplete
	to every $V_i$. Moreover, by Claim~\ref{claim:15},
	the same holds for every pair of distinct cliques
	among $V_1,\ldots,V_5$. Since $D$ is complete to
	$B_1\cup B_2$ and anticomplete to $A\cup C$,
	it follows that any two distinct cliques among
	$\mathcal{F}=\{V_1,V_2,V_3,V_4,V_5,B_1,B_2,D\}$
	are either complete or anticomplete to each other. By Claim~\ref{claim:6}, every vertex of $B_2$
	is of type $T_2$ or $T_5$. We distinguish two cases.
	
	Suppose first that
	$N_A(e)=T_2=\{v_1,v_3,v_4\}$ for every $e\in B_2$.
	Let $S_1=V_1\cup V_4\cup D$ and
	$S_2=V_3\cup V_5\cup B_1$, and put
	$P=S_1\cup S_2$ and $Q=V_2\cup B_2$.
	Then $V(G)=P\mathbin{\cup}Q$.
	By Claim~\ref{claim:15} and the preceding adjacency
	relations, the three cliques $V_1,V_4,D$ are pairwise
	anticomplete, and the three cliques $V_3,V_5,B_1$
	are also pairwise anticomplete.
	Consider the auxiliary graph $H$ whose vertex set is
	$V(H)=\{V_1,V_4,D,V_3,V_5,B_1\}$, where two vertices
	of $H$ are adjacent if and only if the corresponding
	cliques in $G$ are complete to each other.
	By the established adjacency relations, $H$ is
	bipartite with bipartition
	$\bigl(\{V_1,V_4,D\},\{V_3,V_5,B_1\}\bigr)$.
	Hence $H$ is perfect.
	Furthermore, $G[P]$ is obtained from $H$ by
	substituting the corresponding cliques for its vertices.
	Since each of these cliques is perfect, Lemma~\ref{lovasz} implies that $G[P]$ is perfect.
	By Claim~\ref{claim:13} and the definition of $V_2$,
	$V_2$ is anticomplete to $B_2$. Consequently,
	$\omega(G[Q])=\max\{|V_2|,|B_2|\}$.
	On the other hand, by Claim~\ref{claim:15},
	$V_1$ is complete to $V_2$, and $D$ is complete
	to $B_2$. Therefore,
	$\omega(G)\geq
	\max\{|V_1|+|V_2|,\allowbreak |D|+|B_2|\}
	\geq\max\{|V_2|+1,\allowbreak |B_2|+1\}
	=\omega(G[Q])+1$,
	where the second inequality follows from the
	nonemptiness of $V_1$ and $D$.
	Thus $\omega(G[Q])<\omega(G)$.
	Since $G[P]$ is perfect, $(P,Q)$ is a perfect
	division of $G$, contradicting the assumption
	that $G$ is an MNPD graph.
	
	Suppose now that
	$N_A(e)=T_5=\{v_2,v_4,v_5\}$ for every $e\in B_2$.
	Let $S_1=V_2\cup V_4\cup D$ and
	$S_2=V_3\cup V_5\cup B_1$, and put
	$P=S_1\cup S_2$ and $Q=V_1\cup B_2$.
	Again, $V(G)=P\mathbin{\cup}Q$.
	By Claim~\ref{claim:15} and the preceding adjacency
	relations, the three cliques $V_2,V_4,D$ are pairwise
	anticomplete, and the three cliques $V_3,V_5,B_1$
	are also pairwise anticomplete.
	Consider the auxiliary graph $H$ with
	$V(H)=\{V_2,V_4,D,V_3,V_5,B_1\}$, where two vertices
	are adjacent if and only if the corresponding cliques
	are complete to each other. As in the above arguments, $H$ is
	bipartite with bipartition
	$\bigl(\{V_2,V_4,D\},\{V_3,V_5,B_1\}\bigr)$,
	and hence is perfect.
	By Lemma~\ref{lovasz}, $G[P]$
	is perfect.
	By Claim~\ref{claim:13} and the definition of $V_1$,
	$V_1$ is anticomplete to $B_2$. Consequently,
	$\omega(G[Q])=\max\{|V_1|,|B_2|\}$.
	Since $V_1$ is complete to $V_2$ and $D$ is complete
	to $B_2$, we obtain
	$\omega(G)\geq
	\max\{|V_1|+|V_2|,\allowbreak |D|+|B_2|\}
	\geq\max\{|V_1|+1,\allowbreak |B_2|+1\}
	=\omega(G[Q])+1$,
	where the second inequality follows from the
	nonemptiness of $V_2$ and $D$.
	Thus $\omega(G[Q])<\omega(G)$.
	Since $G[P]$ is perfect, $(P,Q)$ is a perfect
	division of $G$, again contradicting the assumption
	that $G$ is an MNPD graph.
	
	Therefore, both possible types of $B_2$ lead to
	a contradiction. Hence no
	$(P_5,J)$-free MNPD graph exists.
	Finally, since the class of $(P_5,J)$-free
	graphs is hereditary, every graph in this class that
	is not perfectly divisible contains an MNPD induced
	subgraph. This contradicts the result above.
	Consequently, every $(P_5,J)$-free graph
	is perfectly divisible.
	This proves Theorem~~\ref{thm:main}.
\end{proof}

\begin{proof}[\bf Proof of Theorem~\ref{thm:codart}]
	Suppose, to the contrary, that there exists a
	$(P_5,\overline{J})$-free graph that is not
	perfectly divisible. Choose an induced subgraph
	minimal with this property.
	Then $G$ is an MNPD graph.
	By Observation~\ref{obs:connected}, \(G\) is connected.
	By Lemmas~\ref{thm:homogeneous}--\ref{lem:codart-clique-homogeneous}, $G$ contains no homogeneous set. We shall use this
	property throughout the proof.
\setcounter{claim}{0}	
	
	\begin{claim}\label{claim:codart-1}
		For every $x\in V(G)$, the graph $G[M(x)]$ is
		imperfect and contains an  $C_5$.
	\end{claim}
	
	\begin{proof}
		Let $G$ be as in the statement, and fix
		$x\in V(G)$. Suppose first that $G[M(x)]$ is perfect.
		Since $x$ is isolated in $G[M(x)\cup\{x\}]$,
		the graph $G[M(x)\cup\{x\}]$ is perfect as well.
		Moreover, every clique in $N(x)$ extends by $x$
		to a clique of $G$, so $\omega(G[N(x)])<\omega(G)$.
		Hence $(M(x)\cup\{x\},N(x))$ is a perfect division
		of $G$, a contradiction. Therefore, $G[M(x)]$
		is imperfect.
		Next, we show that $G[M(x)]$ is paw-free.
		Indeed, if $G[M(x)]$ contained an  paw,
		then this paw together with $x$ would induce a \(\overline{J}\), since $x$ is anticomplete to $M(x)$.
		This is a contradiction.
		By Lemma~\ref{lem:spgt}, $G[M(x)]$ contains an
		odd hole or an  odd antihole.
		Since every odd hole of length at least seven
		contains an  $P_5$ on five consecutive
		vertices, and $G[M(x)]$ is $P_5$-free, every
		odd hole in $G[M(x)]$ has length five.
		Moreover, a paw-free graph contains no 
		odd antihole of length at least seven.
		Indeed, suppose that $G[v_1,v_2,\ldots,v_\ell]$
		is an odd antihole, where $\ell\geq 7$,
		with the vertices labelled in the cyclic order
		of the underlying cycle. Then $G[\{v_1,v_3,v_5\}]$
		is a triangle, while $v_2$ is adjacent to
		$v_5$ and nonadjacent to $v_1$ and $v_3$.
		Hence $G[\{v_1,v_2,v_3,v_5\}]$ is a paw,
		a contradiction.
		Consequently, $G[M(x)]$ contains an 
		odd hole or an odd antihole of length five.
		Since both an odd hole and an odd antihole of
		length five are isomorphic to $C_5$, it follows
		that $G[M(x)]$ contains an  $C_5$.
		This proves Claim~\ref{claim:codart-1}.
	\end{proof}

	\begin{claim}\label{claim:codart-2}
		For every $x\in V(G)$, if $G[M(x)]$ contains a
		$C_5$, say $C$, then $M(C)=\{x\}$.
	\end{claim}
	
	\begin{proof}
		Let $G$ be as in the statement, and fix $x\in V(G)$.
		Let $C=v_1v_2v_3v_4v_5v_1$ be a $C_5$ in
		$G[M(x)]$. Since $C\subseteq M(x)$, we have $x\in M(C)$.
		We first show that every vertex $y\in N(C)$ is either
		complete or anticomplete to $M(C)$. Suppose first that
		$y$ has two consecutive neighbors on $C$. By cyclic
		symmetry, assume that $yv_1,yv_2\in E(G)$. If
		$yv_3\notin E(G)$, then $G[\{y,v_1,v_2,v_3\}]$
		is a paw. If $yv_3\in E(G)$ and
		$yv_4\notin E(G)$, then $G[\{y,v_2,v_3,v_4\}]$
		is a paw. If $yv_3,yv_4\in E(G)$ and
		$yv_5\notin E(G)$, then $G[\{y,v_3,v_4,v_5\}]$
		is a paw. Otherwise, $y$ is complete to $C$, and
		$G[\{y,v_1,v_2,v_4\}]$ is a paw. Thus
		$C\cup\{y\}$ contains a paw. Since $G$ is
		\(\overline{J}\)-free and every vertex of $M(C)$ is anticomplete
		to $C$, it follows that $y$ is complete to $M(C)$.
		Next, suppose that $y$ has no two consecutive neighbors
		on $C$. Since $y\in N(C)$ and $\alpha(C_5)=2$, by cyclic
		symmetry, we may assume that $N_C(y)=\{v_1\}$ or
		$N_C(y)=\{v_1,v_3\}$. If $yz\in E(G)$ for some
		$z\in M(C)$, then $\mathbf{P}(z,y,v_1,v_2,v_3)$ or
		$\mathbf{P}(z,y,v_1,v_5,v_4)$, respectively, is a $P_5$,
		a contradiction. Hence $y$ is anticomplete
		to $M(C)$.
		
	Consequently, every vertex of $N(C)$ is either
	complete or anticomplete to $M(C)$.
	Since every vertex of $C$ is anticomplete to $M(C)$,
	every vertex outside $M(C)$ is either complete or
	anticomplete to $M(C)$.
	Moreover, $x\in M(C)$ and $C$ is nonempty, so
	$M(C)$ is a nonempty proper subset of $V(G)$.
	If $|M(C)|\geq 2$, then $M(C)$ is a 
	homogeneous set of $G$.
		By Lemma~\ref{thm:homogeneous}--\ref{lem:codart-clique-homogeneous}, $G$ has no  homogeneous set. Therefore,
		$M(C)=\{x\}$. This proves Claim~\ref{claim:codart-2}.
	\end{proof}

	\begin{claim}\label{claim:codart-3}
		Let $x\in V(G)$, and let $C=v_1v_2v_3v_4v_5v_1$ be a
		$C_5$ in $G[M(x)]$. For every
		$y\in V(G)\setminus(V(C)\cup\{x\})$, if $xy\in E(G)$,
		then $N_C(y)=V(C)$ or
		$N_C(y)=\{v_i,v_{i+1},v_{i+3}\}$ for some
		$i\in\mathbb Z_5$; if $xy\notin E(G)$, then
		$N_C(y)=\{v_i,v_{i+2}\}$ for some $i\in\mathbb Z_5$.
	\end{claim}
	
	\begin{proof}
		By Claim~\ref{claim:codart-2}, $M(C)=\{x\}$.
		Hence $N_C(y)\neq\emptyset$. Suppose first that $xy\in E(G)$. We first show that
		$V(C)\setminus N_C(y)$ is a stable set. Otherwise, by
	    symmetry of $C$, we may assume that $yv_1\in E(G)$,
		while $yv_2,yv_3\notin E(G)$. Then
		$\mathbf{P}(x,y,v_1,v_2,v_3)$ is a $P_5$, a contradiction.
		Thus $|N_C(y)|\geq 3$.
		If $|N_C(y)|=4$, let $v_j$ be the unique nonneighbor
		of $y$ on $C$. Then $G[\{y,v_{j+2},v_{j+3}\}]$ is
		a triangle, $x$ is pendant to this triangle at $y$,
		and $v_j$ is isolated from the other four vertices.
		Hence $G[\{x,y,v_{j+2},v_{j+3},v_{j}\}]$ is a co-dart, a
		contradiction. Therefore, $|N_C(y)|\in\{3,5\}$.
		If $|N_C(y)|=3$, the two nonneighbors of $y$ on $C$
		are nonconsecutive. Hence
		$N_C(y)=\{v_i,v_{i+1},v_{i+3}\}$ for some
		$i\in\mathbb Z_5$. Consequently,
		$N_C(y)=V(C)$ or
		$N_C(y)=\{v_i,v_{i+1},v_{i+3}\}$ for some
		$i\in\mathbb Z_5$.
		
		Next, suppose that $xy\notin E(G)$. Then $y\in M(x)$.
		By Claim~\ref{claim:codart-1}, $G[M(x)]$ is paw-free.
		We first show that $y$ has no two consecutive
		neighbors on $C$. Suppose that
		$yv_i,yv_{i+1}\in E(G)$. Then
		$G[\{y,v_i,v_{i+1}\}]$ is a triangle. Since
		$v_{i+4}$ is adjacent to $v_i$ but not to $v_{i+1}$,
		paw-freeness implies that $yv_{i+4}\in E(G)$.
		Similarly, since $v_{i+2}$ is adjacent to
		$v_{i+1}$ but not to $v_i$, we have
		$yv_{i+2}\in E(G)$. However,
		$G[\{y,v_i,v_{i+4},\}]$ is a triangle, while $v_{i+2}$
		is adjacent to $y$ and nonadjacent to $v_i,v_{i+4}$.
		Thus $G[\{y,v_i,v_{i+4},v_{i+2}\}]$  is a paw, a contradiction.
		Hence $N_C(y)$ is a nonempty stable set. If $N_C(y)=\{v_i\}$, then
		$\mathbf{P}(y,v_i,v_{i+1},v_{i+2},v_{i+3})$ is a $P_5$,
		a contradiction. Hence $|N_C(y)|=2$, and its two
		vertices are nonconsecutive on $C$. Therefore,
		$N_C(y)=\{v_i,v_{i+2}\}$ for some $i\in\mathbb Z_5$.
		This proves Claim~\ref{claim:codart-3}.
	\end{proof}

	\begin{claim}\label{claim:codart-4}
		For every $x\in V(G)$, the graph $G[M(x)]$ is
		isomorphic to $C_5$.
	\end{claim}
	
	\begin{proof}
		By Claim~\ref{claim:codart-1}, there exists a
		$C_5$, say $C=v_1v_2v_3v_4v_5v_1$, in $G[M(x)]$.
		By Claim~\ref{claim:codart-2}, $M(C)=\{x\}$. Suppose, for a contradiction, that $M(x)\neq V(C)$.
		Choose $y\in M(x)\setminus V(C)$. By
		Claim~\ref{claim:codart-3} and cyclic symmetry,
		we may assume that $N_C(y)=\{v_1,v_3\}$. Hence
		$C'=v_1yv_3v_4v_5v_1$ is another $C_5$ in
		$G[M(x)]$. By Claim~\ref{claim:codart-2},
		$M(C')=\{x\}$.
		Let $z\in V(G)\setminus(V(C)\cup\{x,y\})$.
		Applying Claim~\ref{claim:codart-3} to $C$ and
		$C'$, respectively, we obtain the following.
		If $xz\in E(G)$, then both $|N_C(z)|$ and
		$|N_{C'}(z)|$ belong to $\{3,5\}$.
		If $xz\notin E(G)$, then
		$|N_C(z)|=|N_{C'}(z)|=2$.
		Since $V(C)\setminus V(C')=\{v_2\}$ and
		$V(C')\setminus V(C)=\{y\}$, we have
		$\bigl||N_C(z)|-|N_{C'}(z)|\bigr|\leq 1$.
		In either case, it follows that
		$|N_C(z)|=|N_{C'}(z)|$. Therefore,
		$zv_2\in E(G)$ if and only if $zy\in E(G)$.
		Moreover, by the construction of $C'$, $v_2$
		and $y$ have the same adjacency to every vertex
		in $\{x,v_1,v_3,v_4,v_5\}$. Consequently,
		$N(v_2)\setminus\{y\}=N(y)\setminus\{v_2\}$.
		Since $v_2y\notin E(G)$, the set $\{v_2,y\}$
		is a  homogeneous set of $G$,
		contradicting Lemma~\ref{thm:homogeneous}. Hence $M(x)=V(C)$, and consequently
		$G[M(x)]\cong C_5$. This proves
		Claim~\ref{claim:codart-4}.
	\end{proof}

	\begin{claim}\label{claim:codart-5}
		The graph $F=\overline G$ is connected.
	\end{claim}
	
	\begin{proof}
		Suppose, for a contradiction, that $F$ is disconnected,
		and let $W$ be a connected component of $F$.
		Choose $x\in W$. By Claim~\ref{claim:codart-4},
		$G[M(x)]\cong C_5$. Hence $|M(x)|=5$.
		Since $M(x)$ is precisely the set of neighbors of $x$
		in $F$, we have $M(x)\subseteq W\setminus\{x\}$.
		Therefore, $|W|\geq 6$. 
		Moreover, since $F$ is disconnected, $W$ is a
		proper subset of $V(F)$.
		Since there are no edges between $W$ and
		$V(F)\setminus W$ in $F$, the set $W$ is complete
		to its complement in $G$. Thus $W$ is a 
		homogeneous set of $G$, a contradiction to Lemmas~\ref{thm:homogeneous}--\ref{lem:codart-clique-homogeneous}. Therefore, $F$ is connected. This proves
		Claim~\ref{claim:codart-5}.
	\end{proof}

	By Claims~\ref{claim:codart-1}--\ref{claim:codart-4},
	every vertex $x\in V(G)$ satisfies
	$G[M(x)]\cong C_5$. Since $N_F(x)=M_G(x)$ and
	$\overline{C_5}\cong C_5$, we have
	$F[N_F(x)]\cong C_5$ for every $x\in V(F)$. By
	Claim~\ref{claim:codart-5}, $F$ is connected. Hence,
	by Lemma~\ref{lem:locally-c5}, $F$ is isomorphic to
	the icosahedral graph. Lemmas~\ref{lem:chordal-peo}
	and~\ref{lem:icosahedron-complement} now imply that
	$G=\overline F$ is perfectly divisible, contradicting
	the assumption that $G$ is an MNPD graph. Therefore, no
	$(P_5,\overline{J})$-free MNPD graph exists.
	Since the class of $(P_5,\overline{J})$-free
	graphs is hereditary, every graph in this class is
	perfectly divisible.
	This proves Theorem~\ref{thm:codart}.
\end{proof}


\section*{Acknowledgement}
The research is partially supported by the Foundation for Cultivated Young Talents of Fujian Province, China (Grant No. 2026350294), by the Natural Science Foundation of Fujian Province, China (Grant No. 2026J001968), by the Youth Foundation of Fujian Province (Grant No. JZ240035), by the Minnan Normal University Foundation (Grant No. KJ2023002), and by the Fujian Key Laboratory of Granular Computing and Applications (Minnan Normal University), the Institute of Meteorological Big Data-Digital Fujian, and the Fujian Key Laboratory of Data Science and Statistics.


\section*{Declaration}

\noindent\textbf{Conflict~of~interest}
The authors declare that they have no known competing financial interests or personal relationships that could have appeared to influence the work reported in this paper.

\vspace{0.3cm}

\noindent\textbf{Data~availability}
Data sharing not applicable to this paper as no datasets were generated or analysed during the current study.

\end{document}